\documentclass{amsart}
\usepackage{amssymb,amsmath,xcolor}
\usepackage[colorlinks=true,linkcolor=red!70!black,citecolor=blue!75!black,urlcolor=blue!75!black,pdfusetitle]{hyperref}

\newtheorem{theorem}{Theorem}[section]
\newtheorem{lemma}[theorem]{Lemma}
\newtheorem{proposition}[theorem]{Proposition}
\newtheorem{corollary}[theorem]{Corollary}
\newtheorem{conjecture}[theorem]{Conjecture}
\theoremstyle{definition}
\newtheorem{fact}[theorem]{Fact}
\newtheorem{definition}[theorem]{Definition}
\theoremstyle{remark}
\newtheorem{remark}[theorem]{Remark}
\newtheorem{step}{Step}
\numberwithin{equation}{section}

\DeclareMathOperator{\Id}{Id}
\DeclareMathOperator{\sech}{sech}
\DeclareMathOperator{\Var}{Var}
\DeclareMathOperator{\Cov}{Cov}
\DeclareMathOperator{\per}{per}
\DeclareMathOperator{\diag}{diag}
\DeclareMathOperator{\rank}{rank}
\DeclareMathOperator{\Img}{Im}
\DeclareMathOperator{\Real}{Re}
\DeclareMathOperator{\sgn}{sgn}
\newcommand{\R}{\mathbb R}
\newcommand{\E}{\mathbb{E}}
\newcommand{\Prob}{\mathbb{P}}
\newcommand{\eps}{\varepsilon}
\def\MR#1{\href{https://mathscinet.ams.org/mathscinet-getitem?mr=#1}{MR#1}}

\begin{document}

\title[Concentration of real zeros of hyperbolic polynomials]{Polynomial concentration of real zeros of Gaussian hyperbolic polynomials}

\author{Yen Q. Do}
\address{Department of Mathematics, University of Virginia, Charlottesville, Virginia 22904, USA}
\email{yqd3p@virginia.edu}

\author{Nhan D. V. Nguyen}
\address{Department of Mathematics and Statistics, Binghamton University (SUNY), Binghamton, NY 13902-6000 \and Department of Mathematics and Statistics, Quy Nhon University, Gia Lai, Vietnam}
\email{nnguyen36@binghamton.edu, nguyenduvinhan@qnu.edu.vn}

\author{Sean O'Rourke}
\address{Department of Mathematics, University of Colorado Boulder, Campus Box 395, Boulder, CO 80309-0395}
\email{sean.d.orourke@colorado.edu}
\thanks{S. O'Rourke has been supported in part by NSF CAREER grant DMS-2143142.}


\begin{abstract}
Let $N_n$ be the number of real zeros of the Gaussian hyperbolic polynomial $P_n(x)=\sum_{j=0}^n\xi_j\binom{L+j-1}{j}^{1/2}x^j$, where the $\xi_j$ are independent standard Gaussian random variables and $L>0$ is fixed. We prove that for every $\varepsilon>0$, there are constants $C,c>0$, depending only on $\varepsilon$ and $L$, such that $\mathbb P(|N_n-\mathbb E N_n|\ge\varepsilon\log n)\le Cn^{-c}$ for all $n\ge2$. For $L=1$, this proves a conjecture of Can and Nguyen in the Gaussian case.  The proof relies on a uniform bound for the $k$-point correlation functions of real zeros of Kac-type Gaussian polynomials, which may be of independent interest.  
\end{abstract}

\maketitle

\section{Introduction}
\subsection{Model and contribution}
Fix $L>0$, and put
    \[
    c_j=\binom{L+j-1}{j}^{1/2}=\Bigl(\frac{\Gamma(L+j)}{\Gamma(L) j!}\Bigr)^{1/2}\quad (j\ge0).
    \]
Let $\xi_0,\xi_1,\dots$ be independent real standard Gaussian random variables. The Gaussian hyperbolic polynomial of degree $n$ is
    \begin{equation}\label{eq:Pn}
    P_n(x)=\sum_{j=0}^n\xi_j c_j x^j.
    \end{equation}
For $L=1$, one has $c_j=1$, and $P_n$ is the Gaussian Kac polynomial. In general, $P_n$ truncates the Gaussian power series with covariance $(1-xy)^{-L}$, whose complex analog is the hyperbolic Gaussian analytic function \cite{HKPV09}. 

Let $N_n$ be the number of real zeros of $P_n$, counted with multiplicity. It is typically of order $\log n$, with fluctuations of order $\sqrt{\log n}$. 
Our main result is a polynomial (in $n$) concentration bound for $N_n$. 
In particular, we prove that for every $\varepsilon>0$, there are constants $C,c>0$, depending only on $\varepsilon$ and $L$, such that 
    \begin{equation} \label{eq:Cctailbnd}
    \mathbb P(|N_n-\mathbb E N_n|\ge\varepsilon\log n)\le Cn^{-c} 
    \end{equation}
for all $n\ge2$ (Theorem \ref{thm.hyperbolic}).
The proof relies on a bound for the $k$-point correlation functions of real zeros of Kac-type Gaussian polynomials that is uniform in $k = O(\log n)$ (Theorem \ref{thm.kpoint}); this result may be of independent interest. 

\subsection{Background}
The study of real zeros of random Kac polynomials goes back to Bloch and P\'olya \cite{BP32}, who bounded the expected number of real zeros by $O(\sqrt n)$ for coefficients taking values in $\{-1,0,1\}$. Littlewood and Offord \cite{LO43,LO45,LO48} showed, for several coefficient laws, that with high probability
    \[
    \frac{\log n}{\log\log n}\ll N_n\ll\log^2n.
    \]
Here and throughout the paper, we use asymptotic notation (such as $O(\cdot), o(\cdot), \ll$) under the assumption that the degree $n$ tends to infinity; see Section \ref{sec:notation} for details. 
Kac \cite{Kac43} obtained an integral formula for the density of real zeros and proved the asymptotics 
    \[
    \E N_n\sim \frac2\pi\log n.
    \]
This asymptotic formula persists for many coefficient laws \cite{EO56, Kac49, St69, IM71I}, and universality results \cite{DHNV15, NNV16, NV22, TV15} explain this stability by comparing local zero statistics for different coefficient laws under moment and non-degeneracy assumptions.

Since $c_j \sim \Gamma(L)^{-1/2}j^{\tau}$, with $\tau=(L-1)/2>-1/2$, hyperbolic polynomials form a subclass of the generalized Kac polynomials $\sum_{j=0}^n\xi_jv_jx^j$, where $v_j \asymp j^{\tau}$ (see \cite{DONV18, Do21}). For such weights, Do, Nguyen, and Vu \cite{DONV18} proved 
    \[
    \E N_n\asymp \log n,
    \]
and, for hyperbolic polynomials,
    \begin{equation}\label{eq:mean}
    \E N_n \sim \frac{\sqrt L +1}{\pi}\log n.
    \end{equation}
The two terms correspond to the real zeros in $[-1,1]$, which contribute $\frac{\sqrt L}{\pi}\log n$, and the real zeros outside $[-1,1]$, which contribute $\frac1\pi\log n$. For $L\ne1$, the two groups of zeros are not distributed alike, which complicates the analysis relative to the Kac case.
    
The fluctuations of $N_n$ are of smaller order. For Kac polynomials with suitable coefficient laws, Maslova \cite{M74D,M74V} proved that
    \[
    \Var N_n\sim\frac4\pi\Bigl(1-\frac2\pi\Bigr)\log n\quad \text{and} \quad  \frac{N_n-\E N_n}{\sqrt{\Var N_n}}\xrightarrow{d}\mathcal N(0,1)
    \]
as $n \to \infty$. Variance asymptotics for generalized Kac polynomials were obtained by Do and Nguyen \cite{DN25} and Nguyen \cite{N26}, a central limit theorem was proved by O. Nguyen and Vu \cite{NV21}, and the non-centered case was studied in \cite{DNOR26}. These results describe deviations of order $\sqrt{\log n}$ from a mean of order $\log n$.

Deviations comparable to the mean lie outside the range of the central limit theorem. Chebyshev's inequality, combined with $\Var N_n\asymp\log n$, only gives a bound of order $1/(\varepsilon^2\log n)$ for deviations of size $\eps\log n$. To obtain stronger bounds in this regime, one typically requires methods different from those used to study the mean, variance, and central limit theorem. 

For example, Dembo, Poonen, Shao, and Zeitouni \cite{DPSZ02} proved that for Kac polynomials of even degree, 
    \[
    \Prob(N_n=0)=n^{-\theta+o(1)}
    \]
for some $\theta>0$. Poplavskyi and Schehr \cite{PS18}, and FitzGerald, Tribe, and Zaboronski \cite{FTZ22} showed that $\theta=3/4$. Similar results have also been extended beyond the Kac ensemble. Schehr and Majumdar \cite{SM07, SM08} connected persistence exponents for diffusion equations with random initial data to gap probabilities for real zeros of certain generalized Kac polynomials, obtaining analogous polynomial decay. Dembo and Mukherjee \cite{DM15} and Ghosal and Mukherjee \cite{GM24} developed general frameworks in Gaussian and non-Gaussian settings, with applications to zero-crossing probabilities, gap events, and related questions for random polynomials and stochastic processes. For general $L>0$, the gap probability is bounded below by a negative power of $n$ by \cite[Theorem 1.1]{GM24}. For every fixed $0<\varepsilon<(1+\sqrt L)/\pi$, the event $N_n=0$ is contained in the deviation event in \eqref{eq:Cctailbnd}. Hence, the probability on the left-hand side of \eqref{eq:Cctailbnd} cannot decay faster than a power of $n$, when $n$ is even. 
The open question is whether it decays polynomially or more slowly. Can and Nguyen \cite{CN25} made the following conjecture for Kac polynomials.
    
\begin{conjecture}[\cite{CN25}] \label{conj}
For random Kac polynomials with mildly regular coefficients and all sufficiently small $\eps>0$, there exist constants $C,c>0$ such that, for all sufficiently large $n$,
    \[
    \Prob(|N_n-\E N_n|\ge\eps\log n)\le Cn^{-c}.
    \]
\end{conjecture}
   
Can and Nguyen proved the lower-tail bound $\Prob(N_n\le\E N_n-\eps\log n)\le Cn^{-c}$ and polynomial bounds for the number of zeros in $[1-n^{-a},1]$ for $a > 0$ and its images under $x\mapsto-x$ and $x\mapsto1/x$. Their upper-tail estimate on the whole line is only $C\exp(-c\sqrt{\log n})$.

Two difficulties arise in proving upper-tail bounds and extending them to general $L>0$.  First, an upper-tail deviation may come from clustering of zeros almost anywhere on the real line, and excluding it requires bounds on $k$-point correlations of zeros with $k\asymp\log n$, uniformly in all locations. Second, for $L\ne 1$, the zeros of $P_n$ outside $[-1,1]$ are the reciprocals of the zeros in $(-1,1)$ of
    \[
    P_n^*(x):= c_n^{-1}x^nP_n(1/x)=\sum_{i=0}^n\frac{c_{n-i}}{c_n} \xi_{n-i} x^i.
    \]
For $L=1$, $P_n^*$ has the same distribution as $P_n$. For $L\ne1$, different techniques are required, and we approximate $P_n$ and $P_n^\ast$  by different stationary Gaussian processes.    
%the stationary comparison for $P_n^*$ has error $O(1/(n(1-|x|)))$ in the variable $t=\tanh^{-1}x$. It is therefore effective only for $1-|x|\gg n^{\beta-1}$, for some $\beta\in(0,1)$, and the edge $1-|x|\ll n^{\beta-1}$ requires a different argument.

\subsection{Main results}
Our first main result addresses Conjecture \ref{conj} in the Gaussian case and extends the bound to all Gaussian hyperbolic polynomials.  

\begin{theorem}\label{thm.hyperbolic}
Fix $L>0$, and let $N_n$ be the number of real zeros of the Gaussian hyperbolic polynomial $P_n(x)$ defined by \eqref{eq:Pn}. For every $\eps>0$, there exist constants $C,c>0$, depending only on $\eps$ and $L$, such that, for all $n\ge2$,
    \[
    \Prob(|N_n-\E N_n|\ge\eps\log n)\le C n^{-c}.
    \]
\end{theorem}
For large $n$, one can use \eqref{eq:mean} to replace the $\eps\log n$ deviation by $\eps' \E N_n$ for some $\eps' > 0$ depending on $\eps$.  Hence, Theorem \ref{thm.hyperbolic} can be stated with $\eps\log n$ replaced by $\eps\E N_n$. 
The optimal exponent $c$ in Theorem \ref{thm.hyperbolic} is not known.

\begin{corollary}[Gaussian Kac polynomials] 
Conjecture \ref{conj} holds for Gaussian Kac polynomials. 
%, and the upper-tail bound $\exp(-c\sqrt{\log n})$ of \cite{CN25} improves to $n^{-c}$.
\end{corollary}

This corollary is the case $L=1$ of Theorem \ref{thm.hyperbolic}. Since \cite{CN25} covers non-Gaussian coefficients, the two results are not comparable outside the Gaussian case. For $L\ne 1$, we are not aware of any earlier concentration results, even for the lower tail. 

Sharp concentration inequalities are also a useful tool for studying almost sure asymptotics for  $N_n$; see \cite{Do26}. Aguirre, Nguyen, and Wang \cite{ANW25} proved related results for orthogonal, elliptic, and Weyl polynomials; Nguyen and Zeitouni \cite{NZ24} treated random trigonometric polynomials; Ancona and Letendre \cite{AL21} studied Kostlan ensembles, including elliptic polynomials; Nguyen \cite{HN23} considered intersections of random eigenfunctions with fixed smooth curves on flat tori; and Basu, Dembo, Feldheim, and Zeitouni \cite{BDFZ20} investigated zeros of stationary Gaussian processes.

The proof of Theorem \ref{thm.hyperbolic} relies on a bound for the $k$-point correlation functions of the real zeros of a class of Kac-type polynomials. 
    
\begin{definition}[Kac-type polynomials] \label{def.kac}
We say that the Gaussian polynomial $Q_n(x)=\sum_{j=0}^n\sigma_j\zeta_jx^j$, where $\sigma_0,\dots,\sigma_n>0$ are deterministic weights and $\zeta_0,\dots,\zeta_n$ are independent standard Gaussian random variables, is Gaussian Kac-type (or just Kac-type for short) with parameters $(C_1,C_2,s_0,A)$, where $0<C_1\le C_2$, $s_0\in(0,1/2]$, and $A\ge 0$, if
\[
C_1\le\sigma_j^2\le C_2\quad(0\le j\le s_0n),\quad  \sigma_j^2\le C_2n^A\quad(s_0 n<j\le n).
\]
\end{definition}

The first condition states that the variance profile is bounded above and below on the first $s_0n$ coefficients, which control the zeros in the region $1-x\gg1/n$. The second condition allows an arbitrary polynomial growth of the remaining coefficients. 

The classical Kac polynomial, with $\sigma_j=1$, is an example of a Kac-type polynomial. If $\sigma_j^2=C(1+o_j(1))$ as $j\to\infty$ with $C>0$, then $Q_n$ is Kac-type with $C_1=\inf_j\sigma_j^2$ and $C_2=\sup_j\sigma_j^2$. Finally, the normalized reciprocal polynomial $P_n^*$ of a hyperbolic polynomial is Kac-type, with $\sigma_j^2=1+O(j/n)$ for $j\le n/2$ and $\sigma_j^2\ll n^{|L-1|}$ for $j>n/2$ (Lemma \ref{l.k-point-bound}).

\begin{theorem}[Uniform $k$-point correlation bound]\label{thm.kpoint}
Let $C_1,C_2,s_0,A$ be as in Definition \ref{def.kac} and let $K_0>0$. There is a constant $n_0=n_0(K_0,C_1,C_2,s_0,A)$ such that for all $n\ge n_0$, every Gaussian Kac-type polynomial $Q_n$ with parameters $(C_1,C_2,s_0,A)$, all integers $1\le k\le K_0\log n$, and all distinct $x_1,\dots,x_k\in(0,1-(\log n)^3/n]$, the $k$-point correlation function $\rho_{Q_n, k}$ of the real zeros of $Q_n$ is given at $(x_1,\dots,x_k)$ by the Kac--Rice formula and satisfies
\[
\rho_{Q_n,k}(x_1,\dots,x_k)\le C_0^{ k}\prod_{j=1}^k\frac1{1-x_j^2},\quad  C_0=\frac{5C_2}{3C_1} \pi^{-1/2}.
\]
\end{theorem}

\begin{remark}
Do and Vu \cite{DV20}, adapting an approach of Nazarov and Sodin \cite{NS12}, proved that the $k$-point correlation function of a $2k$-nondegenerate real Gaussian analytic function satisfies local two-sided bounds
    \[
    \rho_k(x_1,\dots,x_k) \asymp \prod_{1\le i<j \le k}|x_i-x_j|,
    \]
with constants depending on the function, $k$, and the
underlying compact interval. This result includes Gaussian
Kac polynomials of degree at least $2k-1$. Their estimates
capture repulsion between zeros but do not provide explicit control of the constants as $k$ varies.

Theorem \ref{thm.kpoint} does not capture repulsion but gives an explicit upper bound with geometric dependence on $k$, uniformly for $k\le K_0\log n$. In particular, it applies to classical Gaussian Kac polynomials. To our knowledge, no previous result provides such a bound with explicit dependence on $k$, even for Kac polynomials.
\end{remark}

Theorem \ref{thm.kpoint} also yields Poisson-type tail bounds for the number of zeros in an
interval.

\begin{corollary}[Factorial moments and Poisson-type tails]\label{c.poisson}
Under the assumptions of Theorem \ref{thm.kpoint}, for every interval $I\subset(0,1-(\log n)^3/n]$ and every integer $1\le m\le K_0\log n$,
    \[
    \E\binom{N_{Q_n}(I)}m\le\frac{(C_0 \ell(I))^m}{m!} \quad\text{and}\quad \Prob\bigl(N_{Q_n}(I)\ge m\bigr)\le\Bigl(\frac{eC_0 \ell(I)}m\Bigr)^m,
    \]
where $N_{Q_n}(I)$ denotes the number of real zeros of $Q_n$ in $I$ and $\ell(I)=\int_I\frac{dx}{1-x^2}$ is the length of $\tanh^{-1}(I)$.
\end{corollary}

\subsection{Strategy of the proof}
We give a high level overview of the proof here; the details and exact definitions will be explained in the forthcoming sections. 
Fix a small $\beta>0$. We treat the zeros in $(-1,1)$ through $P_n$ and those in $\{|x|>1\}$ through the reciprocal polynomial $P_n^*$. In the variable $t=\tanh^{-1}x$, the zero density is nearly constant, so most zeros lie in a \textit{core}. The remaining zones carry $o(\log n)$ zeros on average, except the edge zone of $P_n^*$ below, which carries at most $C\beta\log n$.

\textit{Core.} In the variable $t$, the normalized polynomial is close to a stationary Gaussian process with covariance $\sech^\lambda(t-s)$, where $\lambda = L$ for $P_n$ and $\lambda = 1$ for $P_n^\ast$. We replace zero counts by sign changes on a net and eventually apply \cite{BDFZ20}. Here, we obtain polynomial losses, which is why the final rate we obtain is polynomial.

\textit{Clustering.} Outside the core, a deviation of order $\eps\log n$ means that $m\asymp\eps\log n$ zeros lie in a zone where the polynomial typically does not have so many roots. If $P_n$ has $m$ zeros in $[a,b]$ with $b-a\le\delta(1-a)$, Rolle's theorem and moment estimates allow us to bound $|P_n(b)|$ by $(C\delta)^m$ times its standard deviation. 
This forces a standard Gaussian into a ball with an exponentially (in $m$) small radius (Lemmas \ref{l.maxineq} and \ref{l.largeN}). Near $0$ and $\pm\infty$, Jensen's formula gives exponential tails. Near $\pm 1$, the argument breaks down. In these intermediate zones, we divide the regions into $k\asymp\log n/\log\log n$ geometric intervals and control the number of real zeros in each interval by exploiting the structure of the correlation matrix (Proposition \ref{p.cluster}).

\textit{Edge of $P_n^*$.} In the region $n^{\beta-1}\ge1-x\ge1/(ne_n^\beta)$, where $\beta\in (0,1)$ and $e_n=\exp(-\log n/\log\log n)$, the previous arguments fail. Instead, we bound factorial moments of order $m\asymp\eps\log n$ using Theorem \ref{thm.kpoint}.

\subsection{Organization and notation} \label{sec:notation}
Section \ref{s.2} provides the basic tools we need for the proof, including a maximal inequality based on Rolle's theorem and a stationary approximation. Section \ref{s.3} proves Theorem \ref{thm.kpoint} and Corollary \ref{c.poisson}, and deduces the bound for $P_n^*$. Section \ref{s.4} proves the clustering bounds outside the core, Section \ref{s.5} proves the concentration in the core, and Section \ref{s.6} proves Theorem \ref{thm.hyperbolic}.

All asymptotic statements are taken in the limit $n\to\infty$, and all implicit constants are independent of $n$. For real quantities $X_n$ and $Y_n \geq 0$, we write $X_n=O(Y_n)$, $X_n\ll Y_n$, or $Y_n\gg X_n$ if $|X_n|\le C Y_n$ for some constant $C>0$. If both $X_n\ll Y_n$ and $X_n\gg Y_n$ hold, we write $X_n\asymp Y_n$. Finally, we write $X_n\sim Y_n$ if $X_n/Y_n\to1$, and $X_n=o(Y_n)$ if $X_n/Y_n\to0$. 

For symmetric matrices, $A\preceq B$ means that $B-A$ is positive semidefinite.

Throughout, $C_V$, $C_M$, $C_L$, $C_{\lambda}$, $C_B$, and $C_\eps$ are fixed constants whose values depend on the context, while $C$ and $c$ are constants that may vary from line to line.

For $S\subset\R$, let $-S=\{-x:x\in S\}$ and $S^{-1}=\{1/x:x\in S\setminus\{0\}\}$. For a real-analytic $f$ and $I\subset\R$, let $N_f(I)$ denote the number of real zeros of $f$ in $I$. For brevity, we write $N_f[a,b)=N_f([a,b))$, $N_n(I)=N_{P_n}(I)$, and $N_n=N_{P_n}(\R)$. 

We write $\|\cdot\|_2$ for the $L^2(\Prob)$ norm and the Euclidean norm, $\|\cdot\|_{2q}$ for the $L^{2q}(\Prob)$ norm, and $\|\cdot\|_F$, $\|\cdot\|_{\mathrm{Tr}}$ for the Frobenius and trace norms.

\section{Preliminaries}\label{s.2}
This section collects variance estimates, a Rolle-type maximal inequality, the basic estimate behind the clustering bounds, and the stationary approximation used in Sections \ref{s.4} and \ref{s.5}.

\subsection{Weights and variances}
Note that $P_n^*(x)=c_n^{-1}x^nP_n(1/x)$ maps the zeros of $P_n$ outside $[-1,1]$ to the zeros of $P_n^*$ in $(-1,1)$, and that the factor $c_n^{-1}$ normalizes the weights. Let $\zeta_i=\xi_{n-i}$ for $0\le i\le n$. Then
    \[
    P_n^*(x)=\sum_{j=0}^na_j\zeta_jx^j,\quad  a_j=\frac{c_{n-j}}{c_n}.
    \]
For $\mathcal P\in\{P_n,P_n^*\}$, we write $\mathcal P(x)=\sum_{j=0}^na_j\zeta_jx^j$, with $\zeta_j=\xi_j$ and $a_j=c_j$ when $\mathcal P=P_n$. Then $\Var\mathcal P(x)=\sum_{j=0}^na_j^2x^{2j}$ and $a_0=1$ in both cases.

We use the binomial series
\begin{equation} \label{e.w.series}
    \sum_{j\ge0}c_j^2x^j=(1-x)^{-L},\quad  |x|<1,
\end{equation}
and the following estimates, valid for all $n\ge1$, with $C\ge1$ depending only on $L$:
\begin{align}
    C ^{-1}(1+j)^{L-1}&\le c_j^2\le C (1+j)^{L-1} &&(j\ge0),\label{e.w.asym}\\
    |a_j^2-1|&\le C  \frac{j+1}n,\quad C ^{-1}\le a_j^2\le C  &&(\mathcal P=P_n^*,\ 0\le j\le n/2),\label{e.om.close}\\
    a_j^2&\le C  n^{|L-1|},\quad \sum_{j=0}^na_j^2\le C  n &&(\mathcal P=P_n^*,\ 0\le j\le n).\label{e.om.max}
\end{align}
Indeed, Stirling's formula \cite[Chapter 1]{EMOT53} gives 
    \[
    \Gamma(L)c_m^2=\frac{\Gamma(m+L)}{\Gamma(m+1)}=m^{L-1}(1+O(1/m)),\quad  m\ge 1,
    \]
which implies \eqref{e.w.asym}. 

For $0\le j\le n/2$,
    \[
    a_j^2=\Bigl(1-\frac{j}{n}\Bigr)^{L-1}\bigl(1+O(n^{-1})\bigr),
    \]
and \eqref{e.om.close} follows since $(1-s)^{L-1}$ is positive and Lipschitz on $[0,1/2]$. 

Finally, 
    \[
    a_j^2= \frac{c_{n-j}^2}{c_n^2} \ll(1+n-j)^{L-1}n^{1-L}\ll n^{|L-1|},
    \]
and 
    \[
    \sum_{j=0}^n a_j^2\ll n^{1-L}\sum_{m\le n}(1+m)^{L-1}\ll n.
    \]

For $\mathcal P\in\{P_n,P_n^*\}$, let $\lambda=L$ if $\mathcal P=P_n$, $\lambda=1$ if $\mathcal P=P_n^*$. We need two-sided bounds on $\Var\mathcal P(x)$ and an upper bound on the variance of the derivatives, both in terms of the quantity $u(x):=\max(1-x,0)+1/n$, which is the natural length scale at $x$.

\begin{lemma}[Variance] 
There is a constant $C_V\ge1$ such that for $\mathcal P\in\{P_n,P_n^*\}$ and all $n\ge1$,
    \begin{equation} \label{e.var.asym}
    C_V^{-1}u(x)^{-\lambda}\le\Var\mathcal P(x) \le C_V u(x)^{-\lambda},\quad  x\in[1/2,1+1/n],
    \end{equation}
and for $m\ge 1$,
    \begin{equation}\label{e.var.der}
    \Var\mathcal P^{(m)}(x) \le(C_V^{ m} m!)^2u(x)^{-2m}\Var\mathcal P(x),\quad  x\in[1/2,1].
    \end{equation}
\end{lemma}
\begin{proof}
We first prove \eqref{e.var.asym}. For $x\in[1,1+1/n]$ and $j\le n$, we have $x^{2j}\in[1,e^2]$, so
    \[
    \Var\mathcal P(x)=\sum_{j=0}^n a_j^2x^{2j} \asymp\sum_{j=0}^na_j^2.
    \]
By \eqref{e.w.asym}, this sum is comparable to $n^L$ for $P_n$; by \eqref{e.om.close} and \eqref{e.om.max}, it is comparable to $n$ for $P_n^*$. Since $u(x)=1/n$ on this interval, \eqref{e.var.asym} follows.

For $x\in[1/2,1]$, we use $\log(1/x)\asymp1-x$. For $P_n$, \eqref{e.w.asym} and a comparison of the sum with $\int_0^n(1+y)^{L-1}e^{-2y\log(1/x)} dy$ yield
    \[
    \Var P_n(x)\asymp(1-x+1/n)^{-L}.
    \]
For $P_n^*$, \eqref{e.om.close} gives
    \[
    \sum_{0\le j\le n/2}a_j^2x^{2j}\asymp\min(n,(1-x)^{-1}),
    \]
while, by \eqref{e.om.max}, the terms with $j>n/2$ contribute at most
    \[
    x^n\sum_{j=0}^na_j^2\ll n e^{-n(1-x)}\ll\min(n,(1-x)^{-1}).
    \]

We now prove \eqref{e.var.der}. Since $\mathbb E|\mathcal P(z)|^2=\sum_{j=0}^na_j^2|z|^{2j}$ is nondecreasing in $|z|$, it follows from Cauchy's formula and Minkowski's inequality in $L^2(\Prob)$ that, for every $r>0$,
    \[
    \|\mathcal P^{(m)}(x)\|_2\le \frac{m!}{r^m}\bigl(\Var\mathcal P(x+r)\bigr)^{1/2}.
    \]
Take $r=u(x)/2$. Then $x+r\in[1/2,1+1/(2n)]$ and $u(x+r)\ge u(x)/2$. Hence, by \eqref{e.var.asym},
    \[
    \Var\mathcal P(x+r) \ll u(x)^{-\lambda}     \ll\Var\mathcal P(x).
    \]
Thus,
    \[
    \Var\mathcal P^{(m)}(x)\ll(m!)^24^mu(x)^{-2m}\Var\mathcal P(x),
    \]
with an implicit constant independent of $m$, and \eqref{e.var.der} follows after enlarging $C_V$.
\end{proof}

The next lemma bounds the density of zeros by $C/u(x)$, which is the order of the density in the variable $t=\tanh^{-1}x$.

\begin{lemma}[First moment]\label{l.EN}
For $\mathcal P\in\{P_n,P_n^*\}$ and $1/2\le a<b\le1$,
    \[
    \E N_{\mathcal P}[a,b]\le\frac{C_V}\pi\int_a^b\frac{dx}{1-x+1/n}.
    \]
\end{lemma}
\begin{proof}
By \eqref{e.var.asym}, $\Var\mathcal P(x)>0$ on $[1/2,1]$. The Kac--Rice formula, see \cite[Theorem 3.2]{AW09}, gives the density of real zeros
    \[
    \rho(x)=\frac{\sqrt{\Var\mathcal P'(x)\Var\mathcal P(x)-\Cov(\mathcal P(x),\mathcal P'(x))^2}}{\pi\Var\mathcal P(x)}\le\frac1\pi\sqrt{\frac{\Var\mathcal P'(x)}{\Var\mathcal P(x)}}\le\frac{C_{V}}{\pi u(x)},
    \]
where the last inequality follows from \eqref{e.var.der} with $m=1$. For $x\le1$, we have $u(x)=1-x+1/n$, and integration over $[a,b]$ gives the claim.
\end{proof}

\subsection{Rolle's theorem and moment bounds}
For a real polynomial $g$, an integer $m\ge1$, and $a<b$, set
    \[
    R_m(g;a,b)=\frac{(b-a)^m}{m!}\max_{a\le x\le b}|g^{(m)}(x)|.
    \]
Rolle's theorem reduces the event that a polynomial has many zeros in an interval to a bound on its value at the right endpoint.
\begin{lemma}\label{l.repeated}
Let $g$ be a real polynomial with at least $m\ge1$ zeros in $[a,b]$, counted with multiplicity. Then $|g(b)|\le R_m(g;a,b)$.
\end{lemma}
\begin{proof}
We may assume $g(b)\ne0$. Let $z_1\le\dots\le z_m$ be the zeros of $g$ in $[a,b]$, listed with multiplicity, and let $\Pi(t)=\prod_{i=1}^m(t-z_i)$; so $\Pi(b)\ne0$. Put $K=g(b)/\Pi(b)$ and $\varphi=g-K\Pi$. Then $\varphi$ vanishes at each $z_i$ at least to the order with which $z_i$ is listed, and $\varphi(b)=0$ with $b\notin\{z_i\}$, so $\varphi$ has at least $m+1$ zeros in $[a,b]$ unless $\varphi\equiv0$. Applying Rolle's theorem $m$ times, $\varphi^{(m)}$ vanishes at some $\xi\in[a,b]$. Since $\Pi^{(m)}\equiv m!$, we get $g^{(m)}(\xi)=K m!$, and
    \[
    |g(b)|=|K||\Pi(b)|=\frac{|g^{(m)}(\xi)|}{m!}\prod_{i=1}^m(b-z_i)\le R_m(g;a,b),
    \]
because $0\le b-z_i\le b-a$.
\end{proof}

For a centered Gaussian $X$ and an integer $q\ge1$, since $(2q-1)!!\le(2q)^q$,
    \begin{equation}\label{e.GM}
    \|X\|_{2q}\le\sqrt{2q} \|X\|_2 .
    \end{equation}

\begin{lemma}[Moment bound]\label{l.maxineq}
Let $\mathcal P\in\{P_n,P_n^*\}$ and $C_M=2C_V^2(1+C_V)^2$. For all integers $m,q\ge1$, all $\delta\in(0,1/2]$, and all $1/2\le a<b<1$ with $b-a\le\delta(1-a)$,
    \[
    \E[R_m(\mathcal P;a,b)^{2q}]\le(2q)^q (C_{M} \delta)^{2mq} (\Var\mathcal P(b))^q.
    \]
\end{lemma}
\begin{proof}
    Note that
    \[
    b-a\le\delta(1-a)\le2\delta(1-b)\le2\delta u(b).
    \]
For $x\in[a,b]$, we have $u(x)\ge u(b)$. By \eqref{e.var.asym},
    \[
    \Var\mathcal P(x)\le C_{V}u(x)^{-\lambda}\le C_{V}u(b)^{-\lambda}\le C_{V}^2\Var\mathcal P(b).
    \]
For $k\ge1$ and $x\in[a,b]$, the variable $\mathcal P^{(k)}(x)$ is centered Gaussian, so \eqref{e.GM} and \eqref{e.var.der} give
    \begin{equation}\label{e.Pk.norm}
    \|\mathcal P^{(k)}(x)\|_{2q}\le\sqrt{2q} C_{V}^{ k+1} k! u(b)^{-k}(\Var\mathcal P(b))^{1/2}.
    \end{equation}

For $x\in[a,b]$, we have
    \[
    |\mathcal P^{(m)}(x)|\le|\mathcal P^{(m)}(b)|+\int_a^b|\mathcal P^{(m+1)}(y)| dy.
    \]
Minkowski's integral inequality, \eqref{e.Pk.norm}, and $b-a\le2\delta u(b)$ imply
    \begin{align*}
    \Bigl\|\max_{a\le x\le b}|\mathcal P^{(m)}(x)|\Bigr\|_{2q}&\le\sqrt{2q} C_{V}^{ m+1}m! u(b)^{-m}(\Var\mathcal P(b))^{1/2}\\
    &\quad  +(b-a)\sqrt{2q} C_{V}^{ m+2}(m+1)! u(b)^{-m-1}(\Var\mathcal P(b))^{1/2}\\
    &\le\sqrt{2q} C_{V}^{ m+1}m! u(b)^{-m}(\Var\mathcal P(b))^{1/2} \bigl(1+2\delta C_{V}(m+1)\bigr).
    \end{align*}
Since $\delta\le1/2$, we have
    \[
    1+2\delta C_{V}(m+1)\le1+C_{V}(m+1)\le(1+C_{V})^{m+1}.
    \]
Multiplying by $(b-a)^m/m!\le(2\delta u(b))^m/m!$ yields
    \begin{align*}
    \|R_m(\mathcal P;a,b)\|_{2q} &\le\sqrt{2q} (2\delta)^m\bigl(C_{V}(1+C_{V})\bigr)^{m+1}(\Var\mathcal P(b))^{1/2}\\
    & \le\sqrt{2q} (C_{M}\delta)^m(\Var\mathcal P(b))^{1/2},
    \end{align*}
with $C_{M}=2C_{V}^2(1+C_{V})^2$. Raising to the power $2q$ gives the claim.
\end{proof}
\begin{lemma}[Multiple zeros in short intervals]\label{l.largeN}
Let $\mathcal P\in\{P_n,P_n^*\}$ and $s\in(0,1)$. There is a constant $C$, depending only on $s$, such that for all integers $m\ge1$, all $\delta\in(0,1/2]$ with $C_M\delta<1$, and all $1/2\le a<b<1$ with $b-a\le\delta(1-a)$,
    \[
    \Prob(N_{\mathcal P}[a,b)\ge m)\le C (C_{M} \delta)^{ms}.
    \]
\end{lemma}
\begin{proof}
Let $\sigma^2=\Var\mathcal P(b)$ and $Q=\mathcal P(b)/\sigma$, so that $Q\sim \mathcal N(0,1)$. If $\mathcal P$ has at least $m$ zeros in $[a,b)\subset[a,b]$, then Lemma \ref{l.repeated} gives $|\mathcal P(b)|\le R_m(\mathcal P;a,b)$. Hence, for every $\rho>0$ and every integer $q\ge1$, Markov's inequality and Lemma \ref{l.maxineq} yield
    \[
    \Prob(N_{\mathcal P}[a,b)\ge m)\le\Prob(|Q|\le\rho)+\Prob(R_m(\mathcal P;a,b)>\rho\sigma)\le\rho+(2q)^q(C_{M}\delta)^{2mq}\rho^{-2q}.
    \]
Choose $q$ such that $2q/(2q+1)\ge s$ and set $\rho=(C_{M}\delta)^{2mq/(2q+1)}$. Both terms on the right equal $(C_{M}\delta)^{2mq/(2q+1)}$ up to the factor $(2q)^q$. Since $C_{M}\delta<1$, this quantity is at most $(C_{M}\delta)^{ms}$. The claim holds with $C=1+(2q)^q$.
\end{proof}
\subsection{Stationary approximation}  
We approximate $P_n$ and $P_n^*$, in the variable $t=\tanh^{-1}x$, by stationary Gaussian processes.

Let 
    \[
    P_\infty(x)=\sum_{j=0}^\infty\xi_jc_jx^j,\quad  |x|<1.
    \]
By \eqref{e.w.series},
    \[
    \E[P_\infty(x)P_\infty(y)]=(1-xy)^{-L}.
    \]
For $x=\tanh t$ and $y=\tanh s$, we have 
    \[
    1-xy=\frac{\cosh(t-s)}{\cosh t\cosh s},\quad  1-x^2=\sech^2t.
    \]
Thus, $Z(t):=(\sech t)^LP_\infty(\tanh t)$ is a centered stationary Gaussian process with covariance $\sech^L(t-s)$. Likewise, let $P_\infty^*(x)=\sum_{i=0}^\infty\zeta_ix^i$, where $\zeta_i=\xi_{n-i}$ for $i\le n$ and $(\zeta_i)_{i>n}$ are further independent standard Gaussian variables. Then $Z^*(t):=(\sech t)P_\infty^*(\tanh t)$ is a centered stationary Gaussian process with covariance $\sech(t-s)$. Both processes are almost surely real-analytic, since $P_\infty$ and $P_\infty^*$ are analytic on $(-1,1)$. Let
    \[
    f_n(t)=\frac{P_n(\tanh t)}{\sqrt{\Var P_n(\tanh t)}}\quad \text{and}\quad  f_n^*(t)=\frac{P_n^*(\tanh t)}{\sqrt{\Var P_n^*(\tanh t)}}.
    \]
For $f\in\{f_n,f_n^*\}$, let $\lambda=L$ if $f=f_n$, and $\lambda=1$ if $f=f_n^*$. For an interval $J\subset\R$, we define
    \[
    \kappa_f(J)=\sup_{t,s\in J}|\Cov(f(t),f(s))-\sech^\lambda(t-s)| \quad \text{and}\quad  \eta_f(J)=\sup_{t\in J}|\Var f'(t)-\lambda|.
    \]

\begin{lemma}[Coupling]\label{l.coupling}
Let $Z(t)$ be a centered stationary Gaussian process with covariance $\sech^\lambda(t)$, and let $W(t)$ be a centered Gaussian process on an interval $J$, jointly Gaussian with $Z(t)$ and $L^2$-differentiable, such that for $t\in J$,
    \[
    \|W(t)-Z(t)\|_2\le\eps_0\le1/4,\quad \|W'(t)-Z'(t)\|_2\le\eps_1\le1.
    \]
Then $f=W/\|W\|_2$ satisfies
    \begin{equation} \label{e.coup.cov}
    \sup_{s,t\in J}|\Cov(f(t),f(s))-\sech^\lambda(t-s)| \le8\eps_0,\quad 
    \sup_{t\in J}|\Var f'(t)-\lambda|\le C(\eps_0+\eps_1),
    \end{equation}
where $C$ depends only on $\lambda$.
\end{lemma}
\begin{proof}
Let $\sigma(t)=\|W(t)\|_2$. Since $\|Z(t)\|_2=1$, we have $|\sigma(t)-1|\le\eps_0$ and $\sigma(t)\ge3/4$. The identity $f-Z=(W-Z-(\sigma-1)Z)/\sigma$ gives
    \[
    \|f(t)-Z(t)\|_2\le2\eps_0/\sigma(t)\le4\eps_0.
    \]
For the first bound in \eqref{e.coup.cov}, we note that $\|f(t)\|_2=\|Z(t)\|_2=1$. The Cauchy--Schwarz inequality yields
    \[
    |\E[f(t)f(s)]-\E[Z(t)Z(s)]|\le\|f(t)-Z(t)\|_2\|f(s)\|_2+\|Z(t)\|_2\|f(s)-Z(s)\|_2\le8\eps_0.
    \]

For the second bound, we first bound $\sigma'$. Stationarity implies $\E[Z(t)Z'(t)]=0$ and $\|Z'(t)\|_2=\sqrt\lambda$, so expanding $W=Z+(W-Z)$ and $W'=Z'+(W'-Z')$ gives 
    \[ |\E[WW']|\le\sqrt\lambda\eps_0+\eps_1+\eps_0\eps_1.
    \]
Since $\sigma'=\E[WW']/\sigma$, it follows that $|\sigma'(t)|\le C(\eps_0+\eps_1)$. From the identity
    \[
    f'-Z'=\frac{W'-Z'}{\sigma}-\frac{(\sigma-1)Z'}{\sigma}-\frac{W\sigma'}{\sigma^2},
    \]
and $\|W\|_2=\sigma$, we obtain 
    \[
    \|f'(t)-Z'(t)\|_2\le C(\eps_0+\eps_1).
    \]
Finally, $\E[f']=0$ and $\Var Z'(t)=\lambda$, so
    \[
    |\Var f'(t)-\lambda|\le\|f'(t)-Z'(t)\|_2(\|f'(t)\|_2+\|Z'(t)\|_2)\le C(\eps_0+\eps_1),
    \]
after enlarging $C$.
\end{proof}

\begin{lemma}[Covariance comparison] \label{l.hyp.coupling}
Let $C_{L}=|L-1|+6$. There are $C$ and $n_0(L)$ such that for $n\ge n_0$, $b\ge C_{L}\log n/n$, and every interval $J=\tanh^{-1}(I)$ with $I\subset[0,1-b]$,
    \begin{equation} \label{e.cov.P}
    \kappa_{f_n}(J)+\eta_{f_n}(J) \le \frac{C}{n}\quad  \text{and}\quad  
    \kappa_{f_n^*}(J)+\eta_{f_n^*}(J) \le \frac{C}{nb}.
    \end{equation}
For $L=1$, $P_n^*$ has the same law as $P_n$, and the first bound also holds for $f_n^*$.
\end{lemma}
\begin{proof}
We use Lemma \ref{l.coupling} in both cases. Implicit constants depend only on $L$.

\textit{Proof of the first bound in \eqref{e.cov.P}.} Write $x=\tanh t$, $W(t)=(\sech t)^LP_n(x)$, and
    \[
    \Delta(x)=P_\infty(x)-P_n(x)=\sum_{j=n+1}^\infty\xi_jc_jx^j.
    \]
Then $W-Z=-H$ with $H(t)=(1-x^2)^{L/2}\Delta(x)$. Since $dx/dt=1-x^2$, we have
    \[
    H'(t)=(1-x^2)^{L/2+1}\Delta'(x)-Lx(1-x^2)^{L/2}\Delta(x).
    \]
For $0\le x\le1-b$, we have $x^{2j}\le e^{-2bj}$, $x^{2j-2}\le e^{2}e^{-2bj}$, and $c_j^2\ll(1+j)^{|L-1|}$ by \eqref{e.w.asym}. With $s=|L-1|+2$, this gives
    \begin{align*}
    \|\Delta(x)\|_2^2+\|\Delta'(x)\|_2^2 \ll \sum_{j=n+1}^\infty j^{s}e^{-2bj} & \le e^{-bn}\sum_{j=1}^\infty j^se^{-bj}\\
    &\ll e^{-bn}b^{-s-1}\ll n^{s+1-C_{L}}=n^{-3}.
    \end{align*}
In the last two steps, we used $b\ge C_{L}\log n/n$ and $s+1-C_{L}=-3$. Since
    \[
    \|H(t)\|_2\le\|\Delta(x)\|_2 \quad\text{and}\quad \|H'(t)\|_2\le\|\Delta'(x)\|_2+L\|\Delta(x)\|_2,
    \]
we get
    \[
    \|W(t)-Z(t)\|_2+\|W'(t)-Z'(t)\|_2\ll n^{-3/2}\le n^{-1},\quad  t\in J.
    \]
Because $f_n=W/\|W\|_2$, Lemma \ref{l.coupling} gives the first bound in \eqref{e.cov.P} for $n$ large.

\textit{Proof of the second bound in \eqref{e.cov.P}.} Write $P_n^*(x)=\sum_{i=0}^\infty a_i\zeta_ix^i$, where $a_i=0$ for $i>n$. Let
    \[
    \Delta^*(x)=P_\infty^*(x)-P_n^*(x)=\sum_{i=0}^\infty(1-a_i)\zeta_ix^i.
    \]
The process $W^*(t)=(\sech t)P_n^*(x)$ satisfies
    \[
    W^*-Z^*=-H^*, \quad  \text{with}\quad H^*=(1-x^2)^{1/2}\Delta^*(x).
    \]
Since $|1-a|\le|1-a^2|$ for $a\ge0$, \eqref{e.om.close} gives $|1-a_i|\ll(i+1)/n$ for $i\le n/2$. For $n/2<i\le n$, the bound \eqref{e.om.max} gives $|1-a_i|^2\ll n^{|L-1|}$, and $1- a_i=1$ for $i>n$. Therefore, for $0\le x\le1-b$,
    \begin{align*}
    \|\Delta^*(x)\|_2^2&\ll n^{-2}(1-x)^{-3}+n^{|L-1|+1}e^{-nb},\\
    \|\Delta^{*\prime}(x)\|_2^2&\ll n^{-2}(1-x)^{-5}+n^{|L-1|+3}e^{-nb}.
    \end{align*}
Since $C_{L}=|L-1|+6$, the second terms are at most $n^{-3}$. Using
    \[
    \|H^*\|_2^2=(1-x^2)\|\Delta^*\|_2^2,\quad  H^{*\prime}=(1-x^2)^{3/2}\Delta^{*\prime}-x(1-x^2)^{1/2}\Delta^*,
    \]
we obtain
    \[
    \|H^*(t)\|_2+\|H^{*\prime}(t)\|_2\ll\frac1{n(1-x)}+n^{-3/2}\ll\frac1{nb}.
    \]
Lemma \ref{l.coupling} applies because $1/(nb)\le1/(C_{L}\log n)\to0$, and it gives the second bound in \eqref{e.cov.P}.

For $L=1$, we have $a_i=1$ for $0 \leq i \leq n$. Since $\zeta_i=\xi_{n-i}$ are independent standard Gaussian random variables, $P_n^*(x)=\sum_{i=0}^n\zeta_i x^i$ has the same law as $P_n$.
\end{proof}

\section{Uniform bounds for correlation functions} \label{s.3}
This section proves Theorem \ref{thm.kpoint}, deduces Poisson-type tails
(Corollary \ref{c.poisson}), and applies both to the reciprocal polynomial $P_n^*$ (Lemma \ref{l.k-point-bound}), which replaces the stationary comparison on the edge zone $n^{\beta-1}\ge1-x\ge1/(ne_n^\beta)$ of Section \ref{s.4}. The proof computes the $k$-point function of the Kac series (Proposition \ref{p.limit}), compares the $2k$-jet covariances of a Kac-type polynomial and of the Kac series in the Loewner order (Lemma \ref{l.tail}, Proposition \ref{p.Sig.comp}), and shows that such a comparison costs a factor $(\mu'/\mu)^k$ (Lemma \ref{l.comp}).

\subsection{Setup}
Fix distinct $x_1,\dots,x_k\in(0,1)$. For $\theta=(\theta_j)\in\R^{2k}$ and $i\ge0$, let
    \[ g_\theta(i)=\sum_{j=1}^k\bigl(\theta_jx_j^i+\theta_{k+j} i x_j^{i-1}\bigr),
    \]
with $ix^{i-1}$ read as $0$ at $i=0$. For weights $w=(w_i)_{i\ge0}$ such that $w_i\ge0$ and $\sum_{i=0}^\infty w_ii^2x_j^{2i}<\infty$, let $P_w(x)=\sum_{i=0}^\infty \sqrt{w_i} \zeta_ix^i$. If $\Sigma_w$ is the covariance matrix of the jet
$(P_w(x_1),\dots,P_w(x_k),P_w'(x_1),\dots,P_w'(x_k))$, then
    \[
    \theta^T\Sigma_w\theta = \sum_{i\ge0}w_i g_\theta(i)^2.
    \] 
Let $\Sigma_n$ correspond to $w_i=\sigma_i^2$ for $i\le n$ and $w_i=0$ for $i>n$ (the jet of $Q_n$), and $\Sigma_\infty$ to $w\equiv1$ (the jet of $P_\infty^*$). For a positive definite $2k\times2k$ matrix $\Sigma$, set
    \[
    \rho(\Sigma) = \int_{\R^k}\prod_{j=1}^k|y_j| \varphi_\Sigma(0,y) dy,
    \]
where $\varphi_\Sigma$ is the centered Gaussian density on $\R^{2k}$ with covariance $\Sigma$ and $(0,y)\in\R^k\times\R^k$.

\begin{fact}[Kac--Rice formula, {\cite[Chapters 3 and 6]{AW09}}, \cite{BD97}] \label{f.KR}
Let $X$ be a centered Gaussian process on $\R$ with $C^1$ paths such that
$(X(y_1),\dots,X(y_k))$ is nondegenerate for all distinct $y_1,\dots,y_k$. For pairwise disjoint bounded Borel sets $I_1,\dots,I_r$ and $m_1+\dots+m_r=k$,
    \[
    \E \prod_{j=1}^r N_X(I_j)\bigl(N_X(I_j)-1\bigr)\cdots\bigl(N_X(I_j)-m_j+1\bigr) = \int_{I_1^{m_1}\times\cdots\times I_r^{m_r}}\rho_k(x) dx,
    \]
where $\rho_k(x_1,\dots,x_k)=\rho(\Sigma)$ and $\Sigma$ is the covariance of the jet of $X$ at $x_1,\dots,x_k$, at every point of distinct coordinates at which $\Sigma\succ0$.
\end{fact}

\begin{lemma}[Comparison] \label{l.comp}
Let $0<\mu\le\mu'$ and let $\Sigma,\Sigma'$ be positive definite $2k\times2k$ matrices with $\mu\Sigma\preceq\Sigma'\preceq\mu'\Sigma$. Then $\rho(\Sigma')\le(\mu'/\mu)^k\rho(\Sigma)$.
\end{lemma}
\begin{proof}
We have $\det\Sigma'\ge\mu^{2k}\det\Sigma$ and $\Sigma'^{-1}\succeq\mu'^{-1}\Sigma^{-1}$, so
    \[
    \varphi_{\Sigma'}(0,y)\le\mu^{-k}(2\pi)^{-k}(\det\Sigma)^{-1/2}\exp\Bigl(-\frac1{2\mu'}(0,y)^T\Sigma^{-1}(0,y)\Bigr).
    \]
The substitution $y=\sqrt{\mu'} v$ then gives the assertion.
\end{proof}

\subsection{The Kac limit}
\begin{proposition}\label{p.limit}
For distinct $x_1,\dots,x_k\in(0,1)$, $\Sigma_\infty$ is positive definite and
    \[
    \rho(\Sigma_\infty)\le\pi^{-k/2}\prod_{j=1}^k(1-x_j^2)^{-1}.
    \]
\end{proposition}

\begin{remark}
Bleher and Di \cite{BD97} derived an exact formula for
$\rho(\Sigma_\infty)$. Matsumoto and Shirai \cite{MS13} showed that the real zeros of $P_\infty^*$ form a Pfaffian point process on $(-1,1)$. We do not use either result; the elementary argument below gives the bound needed here.
\end{remark}

\begin{proof}
We use the Hardy space $H^2$ of power series $h(z)=\sum_{i=0}^\infty h_iz^i$ with real coefficients and $\|h\|^2=\sum_{i=0}^\infty h_i^2<\infty$ (see \cite{Duren70}). The proof has four steps.
\begin{step}[Nondegeneracy]
For $\theta\in\R^{2k}$, let $g_\theta(z)=\sum_{i=0}^\infty g_\theta(i)z^i$. Then
    \[
    g_\theta(z)=\sum_{j=1}^k\Bigl(\frac{\theta_j}{1-x_jz}+\frac{\theta_{k+j}z}{(1-x_jz)^2}\Bigr)\in H^2,
    \]
and
    \[
    \theta^T\Sigma_\infty\theta=\|g_\theta\|^2.
    \]
If $g_\theta\equiv0$, the poles $1/x_j$ are distinct, so comparing double poles gives $\theta_{k+j}=0$, and then simple poles give $\theta_j=0$.
\end{step}

\begin{step}[Conditioning]
Let $k_y(z)=(1-yz)^{-1}$ for $y\in(-1,1)$, so $\langle h,k_y\rangle=h(y)$. Let $\mathcal W$ be the isonormal Gaussian process on $H^2$, so that $P_\infty^*(x)=\mathcal W(k_x)$. Let
    \[
    B(z)=\prod_{j=1}^k\frac{z-x_j}{1-x_jz}\quad \text{and}\quad \mathcal M=\{h\in H^2:h(x_j)=0\text{ for }1\le j\le k\}.
    \]
Then $\mathcal M=BH^2$. Indeed, $BH^2\subset\mathcal M$ is clear. Conversely, if $h\in\mathcal M$, then $h/B$ is analytic in the unit disk, and $|B|\to1$ at the unit circle, so $h/B\in H^2$ (see \cite{Duren70}). Multiplication by $B$ is an isometry of $H^2$ because $|B|=1$ on the circle. Conditioning on $\{P_\infty^*(x_j)=0\}_{j=1}^k$ replaces $\mathcal W(h)$ by $\mathcal W(\Pi_{\mathcal M}h)$, where $\Pi_{\mathcal M}$ is the orthogonal projection onto $\mathcal M$. We claim that $\Pi_{\mathcal M}k_y=B(y) Bk_y$. The function $B(y)Bk_y$ belongs to $\mathcal M$, and for $u\in H^2$,
    \[
    \langle Bu,k_y-B(y)Bk_y\rangle=(Bu)(y)-B(y)\langle u,k_y\rangle=0.
    \]
Hence, the conditioned process $\mathcal W(\Pi_{\mathcal M}k_x)$ has covariance
    \[
    \langle\Pi_{\mathcal M}k_x,\Pi_{\mathcal M}k_y\rangle=B(x)B(y)\langle k_x,k_y\rangle=\frac{B(x)B(y)}{1-xy}.
    \]
Since $B(x_j)=0$ for all $j$, differentiating this covariance at $(x_j,x_\ell)$ shows that the conditional law of $\zeta=((P_\infty^*)'(x_j))_{j=1}^k$ is $\mathcal N\bigl(0,(B'(x_j)B'(x_\ell)K_{j\ell})_{j,\ell=1}^k\bigr)$, where $K_{j\ell}=(1-x_jx_\ell)^{-1}$. The matrix $K=(K_{j\ell})_{j,\ell=1}^k$ is the covariance matrix of $(P_\infty^*(x_j))_{j=1}^k$. Let $\tilde\zeta\sim \mathcal N(0,K)$. Then
    \[
    \rho(\Sigma_\infty)=(2\pi)^{-k/2}(\det K)^{-1/2}\prod_{j=1}^k|B'(x_j)|\;\E\prod_{j=1}^k|\tilde\zeta_j|.
    \]
Cauchy's determinant formula (see \cite{Kra99}) gives
    \[
    \det K=\frac{\prod_{1\le j<\ell\le k}(x_j-x_\ell)^2}{\prod_{j,\ell=1}^k(1-x_jx_\ell)}.
    \]
Also,
    \[
    B'(x_j) = \frac1{1-x_j^2} \prod_{\substack{1\le\ell\le k\\ \ell\ne j}}\frac{x_j-x_\ell}{1-x_jx_\ell}.
    \]
Comparing the two formulas gives $\prod_{j=1}^k|B'(x_j)|=\det K$. Therefore,
    \[
    \rho(\Sigma_\infty)=(2\pi)^{-k/2}(\det K)^{1/2} \E\prod_{j=1}^k|\tilde\zeta_j|.
    \]
\end{step}

\begin{step}[Reduction to a permanent]
    Let $D=\diag((1-x_j^2)^{1/2})_{j=1}^k$, $\Gamma=DKD$, and $X=D\tilde\zeta\sim \mathcal N(0,\Gamma)$. The matrix $\Gamma$ has a unit diagonal. We have
    \[
    \det K=\det\Gamma\prod_{j=1}^k(1-x_j^2)^{-1},\quad  \E\prod_{j=1}^k|\tilde\zeta_j|=\prod_{j=1}^k(1-x_j^2)^{-1/2} \E\prod_{j=1}^k|X_j|,
    \]
so that
    \[
    \rho(\Sigma_\infty)=(2\pi)^{-k/2}(\det\Gamma)^{1/2}\prod_{j=1}^k(1-x_j^2)^{-1} \E\prod_{j=1}^k|X_j| .
    \]
    
Let $X'$ be an independent copy of $X$ and $Z_j=X_j+iX_j'$. Then $Z$ is a circular complex Gaussian vector with $\E[Z_j\bar Z_\ell]=2\Gamma_{j\ell}$ and $\E[Z_jZ_\ell]=0$. By Wick's formula \cite[Theorem 1.28]{Jan97}, only pairings of each $Z_j$ with some $\bar Z_\ell$ contribute to $\E\prod_{j=1}^k|Z_j|^2$, and so $\E\prod_{j=1}^k|Z_j|^2=\per(2\Gamma)$, where $\per$ denotes the permanent. Since $|X_j|\le|Z_j|$, the Cauchy--Schwarz inequality gives
    \[
    \E\prod_{j=1}^k|X_j| \le \E\prod_{j=1}^k|Z_j|\le\Bigl(\E\prod_{j=1}^k|Z_j|^2\Bigr)^{1/2}=2^{k/2}(\per\Gamma)^{1/2}.
    \]
Consequently,
    \[
    \rho(\Sigma_\infty)\le\pi^{-k/2}\prod_{j=1}^k(1-x_j^2)^{-1}(\det\Gamma \per\Gamma)^{1/2}.
    \]
\end{step}

\begin{step}[Borchardt's identity]
Let $M=((x_j^{-1}-x_\ell)^{-1})_{j,\ell=1}^k$. Borchardt's identity \cite{Kra99} states that, for the Hadamard product $M\circ M$,
    \[
    \det(M\circ M)=\det M \per M.
    \]
Since $K=\diag(x_j^{-1})_{j=1}^kM$ and $K\circ K=\diag(x_j^{-2})_{j=1}^k(M\circ M)$, and since the determinant and the permanent are both multiplicative in the rows, we get
    \[
    \det(K\circ K)=\det K \per K.
    \]
Conjugating with $D$ in the same way gives
    \[
    \det(\Gamma\circ\Gamma)=\det\Gamma \per\Gamma.
    \]
By Schur's product theorem, $\Gamma\circ\Gamma\succeq0$, and its diagonal entries equal $1$. Hadamard's inequality (see \cite[Corollary 7.8.3]{HJ13}) gives $\det(\Gamma\circ\Gamma)\le1$. Therefore, $\det\Gamma \per\Gamma\le1$, which proves the proposition. \qedhere
\end{step} 
\end{proof}

\subsection{Tail of jet sequences}
\begin{lemma}\label{l.tail}
Let $0<x_j\le1-b$ for $1\le j\le k$, where $0<b\le1/2$. Then for every $\theta\in\R^{2k}$ and integer $N\ge0$,
    \[
    \sum_{i=N+1}^\infty g_\theta(i)^2 \le (4/b)^{4k+2}e^{-3Nb/4} \theta^T\Sigma_\infty\theta.
    \]
\end{lemma}
\begin{proof}
With $B$ as in the proof of Proposition \ref{p.limit}, let $\Pi$ be the orthogonal projection of $H^2$ onto $B^2H^2$, $\Pi h=B^2P_+(\overline{B^2}h)$ with $P_+$ the Riesz projection. For $h\in B^2H^2$, $h(x_j)=h'(x_j)=0$, so 
    \[
    \langle h,g_\theta\rangle=\sum_{j=1}^k(\theta_jh(x_j)+\theta_{k+j}h'(x_j))=0.
    \]
Therefore,
    \[
    g_\theta(i)=\langle z^i,g_\theta\rangle=\langle z^i-\Pi z^i,g_\theta\rangle,
    \]
and the Cauchy--Schwarz inequality yields
    \[
    g_\theta(i)^2\le\|g_\theta\|^2(1-\|\Pi z^i\|^2).
    \]
Let $B^2=\sum_{r=0}^\infty \gamma_r z^r$. The coefficients $\gamma_r$ are real, and $\sum_{r=0}^\infty\gamma_r^2=1$ since $|B|=1$ on the circle $|z|=1$. On the circle, 
    \[
    \overline{B^2}z^i=\sum_{r=0}^\infty\gamma_rz^{i-r} \quad \text{and}\quad  \|\Pi z^i\|^2=\sum_{r=0}^{i}\gamma_r^2.
    \]
Therefore, 
    \[
    g_\theta(i)^2\le T(i) \theta^T\Sigma_\infty\theta,\quad  T(i):=\sum_{r=i+1}^\infty\gamma_r^2.
    \]
We bound $\gamma_r$ by Cauchy's estimate on $|z|=\rho=1+b/2$. The poles $1/x_j\ge1/(1-b)\ge1+b$ lie outside the disk $\{|z|\le\rho\}$. On $|z|=\rho$, we have
    \[
    |z-x_j|\le\rho+x_j\le2\quad \text{and}\quad |1-x_jz|\ge1-(1-b)\rho\ge b/2.
    \]
Thus, $|B^2|\le(4/b)^{2k}$ on this circle and $\gamma_r^2\le(4/b)^{4k}\rho^{-2r}$. Since $\rho^2\ge1+b$ and $b\le1/2$, we have $\rho^{-2}\le(1+b)^{-1}$, $1-\rho^{-2}\ge2b/3$, and $(1+b)^{-i}\le e^{-3ib/4}$. Summing the geometric series implies
    \[
    T(i)\le(4/b)^{4k}\frac3{2b}e^{-3(i+1)b/4}.
    \]
Summing over $i\ge N+1$ and using $1-e^{-3b/4}\ge0.6b$, we get
    \[
    \sum_{i=N+1}^\infty T(i)\le\frac5{2b^2}(4/b)^{4k}e^{-3Nb/4}\le(4/b)^{4k+2}e^{-3Nb/4},
    \]
and the claim follows.
\end{proof}

\subsection{Comparison of jet covariances}
We compare the jet covariances of $Q_n$ and $P_\infty^*$ in the Loewner order.

\begin{proposition}\label{p.Sig.comp}
Let $C_1,C_2,s_0,A$ be as in Definition \ref{def.kac} and $K_0>0$. There exists a constant $n_0=n_0(K_0,C_1,C_2,s_0,A)$ such that for all $n\ge n_0$, all Kac-type $Q_n$ with these parameters, all $b\in[(\log n)^3/n,1/2]$, $1\le k\le K_0\log n$, and distinct $x_1,\dots,x_k\in(0,1-b]$,
    \[
    \frac34C_1 \Sigma_\infty \preceq \Sigma_n \preceq \frac54C_2 \Sigma_\infty.
    \]
\end{proposition}
\begin{proof}
Let $N=\lfloor s_0n\rfloor\le n/2$ and $\theta\in\R^{2k}$. Then, $Nb\ge s_0(\log n)^3/2$. Lemma \ref{l.tail} gives
    \begin{equation}\label{e.tail.use}
    \sum_{i>N}g_\theta(i)^2\le t_n \theta^T\Sigma_\infty\theta,\quad  t_n=(4n)^{4k+2}\exp\Bigl(-\frac38 s_0(\log n)^3\Bigr).
    \end{equation}
Since $k\le K_0\log n$, there is $n_0$ with $t_n\le\min\{1/4, C_2n^{-A}/4\}$ for $n\ge n_0$. By the first Kac-type condition and \eqref{e.tail.use},
    \[
    \theta^T\Sigma_n\theta\ge C_1\sum_{i\le N}g_\theta(i)^2\ge\frac34C_1\theta^T\Sigma_\infty\theta.
    \]
By both conditions, as $i>N$ implies $i>s_0n$,
    \[
    \theta^T\Sigma_n\theta\le C_2\sum_{i\le N}g_\theta(i)^2+C_2n^A\sum_{i>N}g_\theta(i)^2\le C_2(1+n^At_n)\theta^T\Sigma_\infty\theta\le\frac54C_2 \theta^T\Sigma_\infty\theta,
    \]
proving the assertion.
\end{proof}

\subsection{Proofs of Theorem \ref{thm.kpoint} and Corollary \ref{c.poisson}}
\begin{proof}[Proof of Theorem \ref{thm.kpoint}]
Let $n\ge n_0$ as in Proposition \ref{p.Sig.comp}. By that proposition and Proposition \ref{p.limit}, $\Sigma_n\succeq\frac34C_1\Sigma_\infty\succ0$, so the jet of $Q_n$ is nondegenerate. For distinct $y_1,\dots,y_{k'}$ with $k'\le n+1$ the vector $(Q_n(y_i))$ is nondegenerate by the Vandermonde determinant, and $K_0\log n\le n+1$ for large $n$. So Fact \ref{f.KR} gives $\rho_{Q_n,k}=\rho(\Sigma_n)$. Lemma \ref{l.comp}, with $\mu=\frac34C_1$ and $\mu'=\frac54C_2$, and Proposition \ref{p.limit} imply
    \[
    \rho_{Q_n,k}(x_1,\dots,x_k)\le\Bigl(\frac{5C_2}{3C_1}\Bigr)^k\rho(\Sigma_\infty)\le C_0^{ k}\prod_{j=1}^k\frac1{1-x_j^2}.\qedhere
    \]
\end{proof}

\begin{proof}[Proof of Corollary \ref{c.poisson}]
Let $N=N_{Q_n}(I)$. By Fact \ref{f.KR} and Theorem \ref{thm.kpoint},
    \[
    \E[N(N-1)\cdots(N-m+1)]=\int_{I^m}\rho_{Q_n,m}(x)dx\le C_0^{ m}\ell(I)^m.
    \]
Dividing by $m!$ gives the first bound. Since $\binom Nm\ge1$ on $\{N\ge m\}$, Markov's inequality and $m!\ge(m/e)^m$ yield the second.
\end{proof}

\subsection{The reciprocal hyperbolic polynomial}
We now apply Theorem \ref{thm.kpoint} to $P_n^*$. This is the form used in Section \ref{s.4}.

\begin{lemma}[Uniform $k$-point bound for $P_n^*$]\label{l.k-point-bound}
Let $K_0>0$. There is a constant $n_0=n_0(K_0,L)$ such that for all $n\ge n_0$, $1\le k\le K_0\log n$, and all distinct $x_1,\dots,x_k\in(0,1-(\log n)^3/n]$, the $k$-point function $\rho^*_{n,k}$ of the real zeros of $P_n^*$ satisfies
    \[
    \rho^*_{n,k}(x_1,\dots,x_k)\le 2^k\prod_{j=1}^k\frac1{1-x_j^2}.
    \]
Moreover, for every interval $I\subset(0,1-(\log n)^3/n]$ and $1\le m\le K_0\log n$,
    \[
    \Prob\bigl(N_{P_n^*}(I)\ge m\bigr)\le\Bigl(\frac{2e \ell(I)}{m}\Bigr)^m .
    \]
\end{lemma}
\begin{proof}
Write $P_n^*(x)=\sum_{i=0}^na_i\zeta_ix^i$. Let $s_0=1/(20C)$, where $C\ge1$ is as in \eqref{e.om.close} and \eqref{e.om.max}. For $i\le s_0n$ and $n\ge20C$, \eqref{e.om.close} gives $|a_i^2-1|\le C(s_0n+1)/n\le1/10$, so $3/4\le a_i^2\le5/4$. For $i\le n$ and $n\ge C$, \eqref{e.om.max} implies $a_i^2\le n^{|L-1|+1}$. Thus, $P_n^*$ is Kac-type with $(C_1,C_2,s_0,A)=(3/4,5/4,s_0,|L-1|+1)$, and 
    \[
    \frac{5C_2}{3C_1}\pi^{-1/2}=\frac{25}9\pi^{-1/2}<2.
    \]
Theorem \ref{thm.kpoint} and Corollary \ref{c.poisson} give both claims.
\end{proof}

\section{Root clustering outside the core}\label{s.4}
This section bounds the probability of an excess of $\eps\log n$ zeros in each zone outside the core. Lemma \ref{l.largeN} treats short intervals; Lemmas \ref{l.near.1}, \ref{l.Fn}, and \ref{l.near.0} treat the sparse zones near $0$ and $\pm1$; Proposition \ref{p.cluster} treats the two intermediate zones by a multiscale argument; and Lemma \ref{l.k-point-bound} treats the edge zone $E_n$ of $P_n^*$.

Throughout, $e_n=\exp(-\log n/\log\log n)$ and $x_0,\beta,C_B,C_\eps>0$ are fixed. The regions are
    \begin{align*}
    A_0&=[0,1-x_0), & A_n&=[1-x_0,1-e_n^\beta),\\
    I_n&=\bigl[1-e_n^\beta,1-\frac1{ne_n^\beta}\bigr), & I_n^\flat&=[1-e_n^\beta,1-n^{\beta-1}),\\
    E_n&=\bigl[1-n^{\beta-1},1-\frac1{ne_n^\beta}\bigr), & B_n&=\bigl[1-\frac1{ne_n^\beta},1-\frac{C_B\log n}n\bigr),\\
    F_n&=\bigl[1-\frac{C_B\log n}n,1-\frac{C_\eps\log n}n\bigr), & C_n&=\bigl[1-\frac{C_\eps\log n}n,1\bigr].
    \end{align*}
We also use the sets $\pm J$ and $\pm J^{-1}$ for these intervals $J$. The zeros of $P_n$ in $J^{-1}$ are the reciprocals of the zeros of $P_n^*$ in $J$, so $N_{n}(J^{-1})=N_{P_n^*}(J)$ almost surely. Since $x\mapsto-x$ maps $P_n$ and $P_n^*$ to polynomials of the same form (replace $\xi_j$ by $(-1)^j\xi_j$), it suffices in each lemma to treat $J$ and $J^{-1}$ for the intervals $J$ above, and the results hold for $-J$ and $-J^{-1}$.

\subsection{Sparse regions}
The sparse zones $A_0^{\pm1}$, $F_n^{\pm1}$, and $C_n^{\pm1}$ carry $O(\log\log n)$ zeros on average.
Jensen's formula handles $A_0^{\pm1}$, and Lemma \ref{l.repeated} handles the other two.

\begin{lemma}[Near $\pm1$]\label{l.near.1}
Let $\eps>0$, $0<C_\eps\le\eps/e^3$, and $n$ large. For $\mathcal I\in\{\pm C_n,\pm C_n^{-1}\}$,
    \[
    \Prob(N_{n}(\mathcal I)\ge\eps\log n)\le2n^{-2\eps/3}.
    \]
\end{lemma}
\begin{proof}
The map $x\mapsto-x$ changes the law of $P_n$ into that of the polynomial with coefficients $(-1)^j\xi_j$, which is again of the form \eqref{eq:Pn}. Hence, it suffices to treat the interval $[y,1]$ with $y=1-C_\eps\log n/n$, for $\mathcal P\in\{P_n,P_n^*\}$. 

Let $m=\lceil\eps\log n\rceil$. If $\mathcal P$ has at least $m$ zeros in $[y,1]$, then Lemma \ref{l.repeated} with $b=1$ gives $|\mathcal P(1)|\le R_m(\mathcal P;y,1)$. For $k\ge0$, $x\in[y,1]$, and $j\ge k$, we have $j!/(j-k)!\le j^k\le n^k$ and $x^{2(j-k)}\le1$. Thus,
    \[
    \Var\mathcal P^{(k)}(x)=\sum_{j=k}^na_j^2\Bigl(\frac{j!}{(j-k)!}\Bigr)^2x^{2(j-k)}\le n^{2k}\Var\mathcal P(1).
    \]
For $x\in[y,1]$, we have
    \[
    |\mathcal P^{(m)}(x)|\le|\mathcal P^{(m)}(1)|+\int_y^1|\mathcal P^{(m+1)}(t)| dt.
    \]
Minkowski's integral inequality, $n(1-y)=C_\eps\log n$, and $m!\ge(m/e)^m$ imply
    \begin{align*}
    \|R_m(\mathcal P;y,1)\|_2 &\le\frac{(1-y)^m}{m!}\bigl(n^m\sqrt{\Var\mathcal P(1)}+(1-y) n^{m+1}\sqrt{\Var\mathcal P(1)}\bigr)\\
    &\le\Bigl(\frac{e C_\eps\log n}m\Bigr)^m e^{C_\eps\log n}\sqrt{\Var\mathcal P(1)}\\
    &\le e^{-m}\sqrt{\Var\mathcal P(1)},
    \end{align*}
where we used $m\ge\eps\log n$ and $C_\eps\le\eps/e^3$. Since $\mathcal P(1)/\sqrt{\Var\mathcal P(1)} \sim \mathcal N(0,1)$, Markov's inequality gives, for every $R>0$,
    \[
    \Prob(N_{\mathcal P}[y,1]\ge m)\le R+\Prob(R_m(\mathcal P;y,1)>R\sqrt{\Var\mathcal P(1)})\le R+e^{-2m}R^{-2}.
    \]
Letting $R=e^{-2m/3}$ proves the claim, since $2e^{-2m/3}\le2n^{-2\eps/3}$.
\end{proof}

\begin{lemma}[The window $F_n$]\label{l.Fn}
Let $\eps>0$, $0<C_\eps<C_B$, $\delta=\min\{1/2,1/(eC_{M})\}$, and $K=\lceil\log(C_B/C_\eps)/|\log(1-\delta)|\rceil$. For large $n$ and $\mathcal I\in\{\pm F_n,\pm F_n^{-1}\}$,
    \[
    \Prob(N_{n}(\mathcal I)\ge\eps\log n)\le C_{1/2} K n^{-\eps/(2K)}.
    \]
\end{lemma}
\begin{proof}
By the symmetry $\xi_j\mapsto(-1)^j\xi_j$ and the identity $N_{n}(J^{-1})=N_{P_n^*}(J)$, it suffices to treat $\mathcal P\in\{P_n,P_n^*\}$ on $F_n=[1-C_B\log n/n, 1-C_\eps\log n/n)$. 
    
For $1\le i\le K+1$, put $y_i=1-C_B(1-\delta)^{i-1}\log n/n$. Then $y_{i+1}-y_i=\delta(1-y_i)$, $y_1\ge1/2$ for large $n$, and $1-y_{K+1}\le C_\eps\log n/n$, so that $F_n\subset\bigcup_{i=1}^K[y_i,y_{i+1})$. If $N_{\mathcal P}(F_n)\ge\eps\log n$, then some interval $[y_i,y_{i+1})$ contains at least $m=\lceil\eps\log n/K\rceil$ zeros. Since $C_{M}\delta\le e^{-1}$, Lemma \ref{l.largeN} with $s=1/2$ bounds the probability of this event by $C_{1/2}Ke^{-m/2}\le C_{1/2} K n^{-\eps/(2K)}$.
\end{proof}

\begin{lemma}[Near $0$ and $\pm\infty$]\label{l.near.0}
Let $x_0\in(0,1)$. There are constants $C,c>0$, depending only on $x_0$ and $L$, such that for $\mathcal I\in\{\pm A_0,\pm A_0^{-1}\}$, all $n\ge1$, and all integers $k\ge1$,
    \[
    \Prob(N_{n}(\mathcal I)\ge k) \le C e^{-ck},\quad \E[N_{n}(\mathcal I)] \le C.
    \]
\end{lemma}
\begin{proof}
By the symmetry $\xi_j\mapsto(-1)^j\xi_j$ and the identity $N_{n}(J^{-1})=N_{P_n^*}(J)$, it suffices to treat $\mathcal I=A_0$ for $\mathcal P\in\{P_n,P_n^*\}$. Implicit constants depend only on $x_0$ and $L$. 

Write $\mathcal P(z)=\sum_{i=0}^na_i\zeta_iz^i$, where $\zeta_0,\dots,\zeta_n$ are independent standard Gaussian random variables. Then $a_0=1$. In the case $\mathcal P=P_n$, we have $a_i\ll(1+i)^{|L-1|/2}$ by \eqref{e.w.asym}. In the case $\mathcal P=P_n^*$, we have $a_i\ll1$ for $i\le n/2$ and $a_i\ll n^{|L-1|/2}$ for $i\le n$ by \eqref{e.om.close} and \eqref{e.om.max}.

Let $r=1-x_0/2$, $r_0=r/(1-x_0)>1$, and $M=\max_{|z|=r}|\mathcal P(z)|$. Since $\E|\zeta_i|\le1$ and $r<1$, in both cases
    \[
    \E M\le\sum_{i=0}^na_ir^i\ll1+n^{1+|L-1|/2}r^{n/2}\ll1.
    \]
By Jensen's formula \cite[Theorem 15.18]{Rud87}, the number of zeros of $\mathcal P$ in the closed disk $\{|z|\le1-x_0\}$, counted with multiplicity, is at most $\log(M/|\mathcal P(0)|)/\log r_0$. In particular, $N_{\mathcal P}[0,1-x_0)\ge k$ forces $|\mathcal P(0)|\le r_0^{-k/2}$ or $M\ge r_0^{k/2}$. Since $\mathcal P(0)=\zeta_0$ is standard Gaussian, $\Prob(|\mathcal P(0)|\le s)\le s$. Markov's inequality gives
    \[
    \Prob\bigl(N_{\mathcal P}[0,1-x_0)\ge k\bigr)\le r_0^{-k/2}+(\E M) r_0^{-k/2}\ll e^{-ck},\quad  c=\frac12\log r_0.
    \]
This is the first bound. Summing over $k\ge1$ gives 
    \[
    \E N_{\mathcal P}[0,1-x_0)=\sum_{k=1}^\infty\Prob(N_{\mathcal P}[0,1-x_0)\ge k)\ll1,
    \]
which is the second bound.
\end{proof}

\subsection{Intermediate regions}
We first record a lower bound on correlation determinants on a geometric grid. 
 
Fix $\mathcal P\in\{P_n,P_n^*\}$. Let $(f,\lambda)=(f_n, L)$ if $\mathcal P=P_n$, and $(f,\lambda)=(f_n^*,1)$ if $\mathcal P=P_n^*$. Let $\delta=\min\{1/2,1/(eC_M)\}$, $\Delta=\frac12|\log(1-\delta)|$, $s_\lambda(m)=\sech^\lambda(\Delta m)$ for $m\in\mathbb Z$, and $S_k=(s_\lambda(j-\ell))_{j,\ell=1}^k$. By Poisson summation \cite[Chapter 4, Theorem 2.4]{SS03}, the symbol of the Toeplitz matrices $S_k$ is
    \[
    f_\lambda(\vartheta)=\sum_{m\in\mathbb Z}s_\lambda(m)e^{im\vartheta}=\Delta^{-1}\sum_{r\in\mathbb Z}\hat s((\vartheta+2\pi r)/\Delta),
    \]
where
    \[
    \hat s(\xi)=\int_\R\sech^\lambda(t)e^{-i\xi t} dt=\frac{2^{\lambda-1}}{\Gamma(\lambda)}\Bigl|\Gamma\Bigl(\frac{\lambda+i\xi}2\Bigr)\Bigr|^2>0
    \]
by \cite[3.985.1]{GR07}. The series converges uniformly because $\hat s$ decays exponentially, so $f_\lambda$ is continuous and positive. Set $\varrho =\min_\vartheta f_\lambda(\vartheta)>0$. For $v\in\R^k$, we have 
    \[
    v^TS_kv=\frac1{2\pi}\int_{-\pi}^{\pi}f_\lambda(\vartheta)\Bigl|\sum_{j=1}^kv_je^{ij\vartheta}\Bigr|^2d\vartheta,
    \]
so
    \[
    S_k\succeq\varrho \Id\quad \text{for all }k.
    \]   

\begin{lemma}[Correlation determinants on a geometric grid] \label{l.det}
Let $0<d\le1/2$, $y_j=1-d(1-\delta)^j$, and $t_j=\tanh^{-1}y_j$ for $1\le j\le k$, and let $\Omega_k$ be the correlation matrix of $(\mathcal P(y_1),\dots,\mathcal P(y_k))$. There is a constant $C_{\lambda}$, depending only on $L$, such that
    \[
    \|\Omega_k-S_k\|_F\le C_{\lambda} d+k \kappa_f([t_1,t_k]).
    \]
In particular, if $C_{\lambda}d\le\varrho/4$ and $k\kappa_f([t_1,t_k])\le\varrho/4$, then $\det\Omega_k\ge(\varrho/2)^k$.
\end{lemma}
\begin{proof}
Since $1-y_j=de^{-2\Delta j}$,
    \[
    t_j=\frac12\log\frac{1+y_j}{1-y_j}=\frac12\log\frac2d+\Delta j+O(de^{-2\Delta j}).
    \]
So
    \[
    t_j-t_\ell=\Delta(j-\ell)+O(de^{-2\Delta\min(j,\ell)}).
    \]
Since $\cosh(a+y)\le e^{|y|}\cosh a$, we get
    \[
    |\sech^\lambda(t_j-t_\ell)-s_\lambda(j-\ell)|\le C s_\lambda(j-\ell) d e^{-2\Delta\min(j,\ell)},
    \]
with $C$ depending only on $\lambda$ and $\delta$. Moreover, $s_\lambda(m)\le2^\lambda e^{-\lambda\Delta|m|}$. Summing squares gives
    \[
    \sum_{j,\ell=1}^\infty d^2e^{-2\lambda\Delta|j-\ell|}e^{-4\Delta\min(j,\ell)}\le Cd^2.
    \]
Hence, the Frobenius norm of the matrix $(\sech^\lambda(t_j-t_\ell)-s_\lambda(j-\ell))_{j,\ell=1}^k$ is at most $Cd$. The matrix $\Omega_k-(\sech^\lambda(t_j-t_\ell))_{j,\ell=1}^k$ has entries bounded by $\kappa_f([t_1,t_k])$, so its Frobenius norm is at most $k\kappa_f([t_1,t_k])$. This proves the first claim.

For the second claim, the smallest eigenvalue of $\Omega_k$ satisfies
    \[
    \lambda_{\min}(\Omega_k)\ge\varrho-\|\Omega_k-S_k\|_F\ge\varrho/2,
    \]
and so $\det\Omega_k\ge(\varrho/2)^k$.
\end{proof}

\begin{proposition}[Clustering on a geometric partition] \label{p.cluster}
Fix $\mathcal P\in\{P_n,P_n^*\}$. Let $\eps>0$, $\delta=\min\{1/2,1/(eC_{M})\}$, and $\beta_{\eps}=\eps|\log(1-\delta)|/3$. There are $x_{*}\in(0,1/2)$ and $n_0=n_0(\eps,L)$ such that for all $n\ge n_0$, $\beta\in(0,\beta_{\eps}]$, $d_{\max}\le x_{*}$, and $d_{\min}\ge2C_{L}\log n/n$ with $\log(d_{\max}/d_{\min})\le\beta\log n/\log\log n$,
    \[
    \Prob(N_{\mathcal P}[1-d_{\max},1-d_{\min})\ge\eps\log n)\le n^{-\eps/4}.
    \]
\end{proposition}
\begin{proof}
We partition the interval into $k\asymp\log n/\log\log n$ pieces of relative length $\delta$. An excess of $m$ zeros produces integers $m_j\ge0$ with $\sum_{j=1}^km_j=m$ such that the $j$-th piece carries at least $m_j$ zeros. By Lemma \ref{l.repeated}, the value of $\mathcal P$ at the right endpoint of a piece is then bounded by the quantity $R_{m_j}$ for that piece. This puts the event in the union of a small-ball event for $k$ normalized values and $k$ events where some $R_{m_j}$ is large. The number of vectors $(m_j)$ is $n^{o(1)}$, so it suffices to bound the probability for each fixed vector by $n^{-\eps/3+o(1)}$.

Choose $x_{*}\in(0,1/2)$ with $C_{\lambda} x_{*}\le\varrho/4$ for $\lambda\in\{L,1\}$. Let $m=\lceil\eps\log n\rceil$ and $k=\lceil\log(d_{\max}/d_{\min})/|\log(1-\delta)|\rceil$. Then
    \begin{equation} \label{eq:asym-k}
    k\le(1+o(1))\frac{\beta}{|\log(1-\delta)|}\frac{\log n}{\log\log n}.
    \end{equation}
Define $I_j=[x_j,x_{j+1})$, where
    \[
    x_j=1-d_{\max}(1-\delta)^{j-1},\quad  1\le j\le k+1.
    \]
Then
    \[
    \bigcup_{j=1}^kI_j\supset[1-d_{\max},1-d_{\min}).
    \]
Moreover,
    \[
    x_{j+1}-x_j=\delta(1-x_j),\quad  1-x_{j+1}\ge(1-\delta)d_{\min}\ge d_{\min}/2.
    \]
The last interval may overshoot $1-d_{\min}$, which only enlarges the region. We may assume $k\ge1$ and $x_1\ge1/2$.

\setcounter{step}{0}
\begin{step}[Reduction]
Suppose that $N_{\mathcal P}[1-d_{\max},1-d_{\min})\ge m$. Then there exist integers $m_j\ge0$ with $\sum_{j=1}^km_j=m$ and $N_j:=N_{\mathcal P}(I_j)\ge m_j$ for $1\le j\le k$. The number of such vectors is at most
    \[
    \binom{m+k-1}{k-1}\le(e(m+k)/k)^k=n^{o(1)},
    \]
since $k\ll\log n/\log\log n$ and $m\asymp\log n$. We fix a vector $(m_j)$.
\end{step}

\begin{step}[Moment bounds]
Let $\nu_j^2=\Var\mathcal P(x_{j+1})$ and $Q_j=\mathcal P(x_{j+1})/\nu_j$. Let
    \[
    R_j=\begin{cases}
    R_{m_j}(\mathcal P;x_j,x_{j+1}) &\text{if}\quad m_j\ge1,\\
    |\mathcal P(x_{j+1})|& \text{if}\quad m_j=0.
    \end{cases}
    \]
If $m_j\ge1$, Lemma \ref{l.repeated} on $[x_j,x_{j+1}]$ gives $|\mathcal P(x_{j+1})|\le R_j$. If $m_j=0$, this inequality is an equality. Hence,
    \[
    \{N_j\ge m_j\text{ for }1\le j\le k\}\subset\{|Q_j|\le R_j/\nu_j\text{ for }1\le j\le k\}.
    \]
For any $q_j>0$, this gives
    \[
    \Prob(N_j\ge m_j,\ 1\le j\le k)\le\Prob\Bigl(\bigcap_{j=1}^k\{|Q_j|\le q_j\}\Bigr)+\sum_{j=1}^k\Prob(R_j> q_j\nu_j).
    \]
For $m_j\ge1$, we apply Lemma \ref{l.maxineq} with $q=k$, as $x_{j+1}-x_j=\delta(1-x_j)$ and $x_j\ge1/2$. For $m_j=0$, we use \eqref{e.GM}, since $R_j/\nu_j=|Q_j|$. Together with $C_{M}\delta\le e^{-1}$ and Markov's inequality, both cases give
    \[
    \Prob(R_j>q_j\nu_j)\le(2k)^ke^{-2km_j} q_j^{-2k}.
    \]
Let $q_j=e^{-m_j}e^{m/(3k)}$. Then $\prod_{j=1}^k q_j=e^{-2m/3}$ and
    \[
    \Prob(R_j> q_j\nu_j)\le(2k)^ke^{-2m/3},\quad  1\le j\le k.
    \]
\end{step}

\begin{step}[Small ball]
The correlation matrix of $(Q_j)_j$ is the matrix $\Omega_k$ of Lemma \ref{l.det} with $d=d_{\max}$. Since
    \[
    1-x_{j+1}\ge d_{\min}/2\ge C_{L}\log n/n,
    \]
Lemma \ref{l.hyp.coupling} gives $\kappa_f([t_1,t_k])\le C/n$ for $P_n$ and $\kappa_f([t_1,t_k])\le C/(C_{L}\log n)$ for $P_n^*$. Since $k\ll\log n/\log\log n$, in both cases, $k \kappa_f([t_1,t_k])\to0$. By the choice of $x_{*}$, Lemma \ref{l.det} yields $\det\Omega_k\ge(\varrho/2)^k$ for large $n$. The vector $Q$ is centered Gaussian, so its density is at most $(2\pi)^{-k/2}(\det\Omega_k)^{-1/2}$. Therefore,
    \[
    \Prob\Bigl(\bigcap_{j=1}^k\{|Q_j|\le q_j\}\Bigr)\le(2/\pi)^{k/2}\frac{\prod_{j=1}^k q_j}{\sqrt{\det\Omega_k}}\le C^k e^{-2m/3},
    \]
    where $C$ depends only on $L$ and $\delta$.
\end{step}

\begin{step}[Summation]
Altogether
    \[
    \Prob(N_{\mathcal P}[1-d_{\max},1-d_{\min})\ge m)\le n^{o(1)}(C^k+k(2k)^k)e^{-2m/3}.
    \]
Here, $C^k=n^{o(1)}$ and by \eqref{eq:asym-k},
    \[
    k(2k)^k=\exp(k\log k+O(k))\le n^{\beta/|\log(1-\delta)|+o(1)}.
    \]
Also, $e^{-2m/3}\le n^{-2\eps/3}$. Since $\beta\le\beta_{\eps}$, we have $\beta/|\log(1-\delta)|\le\eps/3$, and therefore the probability is at most $n^{-\eps/3+o(1)}\le n^{-\eps/4}$ for large $n$. \qedhere
\end{step}
\end{proof}

\begin{lemma}[The regions $A_n$ and $B_n$] \label{l.optimal.An}
Let $\eps>0$, $x_0\in(0,x_{*}]$, $C_B\ge2C_{L}$, and $\beta\in(0,\beta_{\eps}]$. For large $n$ and $\mathcal I\in\{\pm A_n^{\pm1},\pm B_n^{\pm1}\}$,
    \[
    \Prob(N_{n}(\mathcal I)\ge\eps\log n)\le n^{-\eps/4}.
    \]
\end{lemma}
\begin{proof}
Apply Proposition \ref{p.cluster}. For $A_n$, take $d_{\max}=x_0$ and $d_{\min}=e_n^\beta$. For $B_n$, take $d_{\max}=1/(ne_n^\beta)$ and $d_{\min}=C_B\log n/n\ge2C_L\log n/n$.
\end{proof}

\begin{lemma}[The region $E_n$ for $P_n^*$] \label{l.optimal.En}
Let $\eps>0$ and $0<\beta<1$ with $\beta\le\eps/(2e^2)$. For large $n$,
    \[
    \Prob(N_{P_n^*}(E_n)\ge\eps\log n)\le n^{-\eps}.
    \]
\end{lemma}
\begin{proof}
Let $K_0=\eps+1$, $m=\lceil\eps\log n\rceil$, $b=1/(ne_n^\beta)$. For large $n$, $m\le K_0\log n$, $E_n\subset(0,1-b]$, and $(\log n)^3/n\le b\le1/2$. Using $1-x^2\ge1-x$,
    \[
    \ell(E_n)\le\int_{1-n^{\beta-1}}^{1-b}\frac{dx}{1-x}=\log\frac{n^{\beta-1}}b=\log(n^\beta e_n^\beta)\le\beta\log n .
    \]
By Lemma \ref{l.k-point-bound}, 
    \[
    \Prob(N_{P_n^*}(E_n)\ge m)\le(2e\beta\log n/m)^m\le(2e\beta/\eps)^m\le e^{-m}\le n^{-\eps}. \qedhere
    \]
\end{proof}

\section{Concentration in the core}\label{s.5}
In the core, $f$ is close to a stationary Gaussian process $Z$, and we transfer the exponential
concentration of \cite{BDFZ20} from $Z$ to $f$ through sign changes on a fine grid.

Let $(Z,\lambda)=(Z,L)$ and $f=f_n$, or $(Z^*,1)$ and $f=f_n^*$, with covariance $\sech^\lambda t$. Zeros of $Z$ are almost surely simple (Bulinskaya's lemma, \cite[Proposition 1.20]{AW09}).

\subsection{Stationary processes}
We record the properties of $Z$ needed to apply \cite{BDFZ20}.

\begin{lemma}\label{l.EZ} 
For every bounded interval $J$,
    \[
    \E[N_Z(J)]=\frac{\sqrt\lambda}\pi|J|.
    \]
Moreover, 
    \[
    \E[Z''(t)^2]=2\lambda+3\lambda^2,\quad  t\in \R.
    \]
\end{lemma}
\begin{proof}
Note that 
    \[
    r(t):=\sech^\lambda t=1-\frac\lambda2t^2+\Bigl(\frac\lambda{12}+\frac{\lambda^2}8\Bigr)t^4+O(t^6).
    \]
So $-r''(0)=\lambda$ and $r^{(4)}(0)=2\lambda+3\lambda^2$. The first claim is the Kac--Rice formula $\E N_Z(J)=\frac{|J|}\pi\sqrt{-r''(0)}$ \cite[Chapter 3]{AW09}, while the second is $\E[Z''(t)^2]=r^{(4)}(0)$.
\end{proof}

\begin{lemma}[Spectral properties] \label{l.spec.Z}
The spectral density of $Z$ is
    \[
    p(\xi)=\frac1{2\pi}\int_\R e^{-i\xi t}\sech^\lambda t dt=\frac{2^{\lambda-1}}{2\pi\Gamma(\lambda)}\Bigl|\Gamma\Bigl(\frac{\lambda+i\xi}2\Bigr)\Bigr|^2>0.
    \]
For every $\kappa\in(0,\pi/2)$ and $\kappa_0\in(0,\kappa/2)$,
    \[
    \int_{\R}e^{\kappa|\xi|}p(\xi) d\xi<\infty \quad \text{and}\quad  \int_{\R}|r(t;\kappa_0)| dt<\infty,
    \]
where 
    \[
    r(t;\kappa_0):=\int_{\R}\cos(\xi t)\cosh(2\kappa_0\xi)p(\xi) d\xi.
    \]
\end{lemma}
\begin{proof}
The formula for $p$ is \cite[3.985.1]{GR07}. By Stirling's formula (see \cite{KS04}),
    \[
    \Bigl|\Gamma\Bigl(\frac{\lambda+i\xi}2\Bigr)\Bigr|^2 \sim 2\pi\Bigl(\frac{|\xi|}2\Bigr)^{\lambda-1}e^{-\pi|\xi|/2}\quad (|\xi|\to\infty).
    \]
Hence,
    \[
    p(\xi)\ll (1+|\xi|)^{\lambda-1}e^{-\pi|\xi|/2},
    \]
which gives the first claim since $\kappa<\pi/2$.

Since $p$ is even, 
    \[
    r(t;\kappa_0)=\int_\R e^{-i\xi t}\cosh(2\kappa_0\xi)p(\xi) d\xi.
    \]
The function $p$ extends meromorphically to $\mathbb C$ and has no poles in $\{|\Img\xi|<\lambda\}$. Fix $\eta\in(0,\lambda)$. Stirling's formula gives
    \[
    |\cosh(2\kappa_0\xi)p(\xi)| \ll_{\lambda,\kappa_0,\eta}(1+|\Real\xi|)^{\lambda-1}e^{-(\pi/2-2\kappa_0)|\Real\xi|}
    \]
uniformly on $|\Img\xi|\le\eta$, and the right side is integrable because $2\kappa_0<\kappa<\pi/2$. Shifting the contour of integration to $\R-i\eta\sgn t$ gives $|r(t;\kappa_0)|\ll e^{-\eta|t|}$, which is integrable.
\end{proof}

\begin{corollary}[Exponential concentration] \label{c.ec.N_Z}
For every $\eps>0$ there are $C,c>0$ depending only on $\eps$ and $L$ such that for $\lambda\in\{L,1\}$ and every bounded interval $J$,
    \[
    \Prob(|N_Z(J)-\E[N_Z(J)]|\ge\eps|J|)\le C e^{-c|J|}.
    \]
\end{corollary}
\begin{proof}
By Lemma \ref{l.spec.Z}, the spectral measure of $Z$ is nonatomic with finite exponential moments, and $r(\cdot ;\kappa_0)$ is integrable for $\kappa_0<\kappa/2$. These are the hypotheses of the exponential-moment case of \cite[Theorem 1.1]{BDFZ20}. By stationarity we may translate $J$ to $[0,|J|]$.
\end{proof}

\subsection{Counting zeros through sign changes}
We now replace zero counts with sign changes on a fine grid, which reduces the comparison of $N_f$ and $N_Z$ to a comparison of finite-dimensional Gaussian vectors.

Let $I=[1-a_n,1-b_n)\subset[1/2,1)$ with $b_n\ge1/n$ and $J_n=\tanh^{-1}(I)$, so that $|J_n|\le\frac12\log(2/b_n)\le\log n$ for $n\ge2$. Let $\delta\in(0,\delta_*]$, $\delta_*=\min\{1/4,1/(4C_M)\}$, and let $t_0<\dots<t_{j_n}$ be a partition of $J_n$ with $t_{j+1}-t_j=\delta$ except possibly for a shorter last gap. Thus, $j_n+1\le3\delta^{-1}\log n$ for large $n$. Put $x_j=\tanh t_j$,
    \[
    N^\sharp_f=\#\{j:f(t_j)f(t_{j+1})<0\},
    \]
and define $N^\sharp_Z$ likewise. Let $\mathcal P=P_n$ if $f=f_n$ and $\mathcal P=P_n^*$ if $f=f_n^*$, so that $N_f(J_n)=N_{\mathcal P}(I)$ almost surely.

\begin{lemma}[Sign changes of $f$] \label{l.Nfn.sign}
There is a constant $C$ such that 
    \[
    \Prob(N_f(J_n)\ne N^\sharp_f)\le C \delta^{1/3}\log n.
    \]
\end{lemma}
\begin{proof}
Almost surely $f(t_j)\ne0$ for all $j$. If every $[x_j,x_{j+1})$ contains at most one zero of $\mathcal P$, every zero is simple and lies in some $(x_j,x_{j+1})$, and by the intermediate value theorem $N_f(J_n)=N^\sharp_f$. From $\tanh a-\tanh b=\tanh(a-b)(1-\tanh a\tanh b)$ and $\tanh\delta\le\delta$, we get 
    \[
    x_{j+1}-x_j\le\delta(1-x_j^2)\le2\delta(1-x_j).
    \]
Lemma \ref{l.largeN}, with $2\delta$ in place of $\delta$, $m=2$, and $s=2/3$, gives 
    \[
    \Prob(N_{\mathcal P}[x_j,x_{j+1})\ge2)\le C(2C_M\delta)^{4/3}.
    \]
Summing over the $j_n\le3\delta^{-1}\log n$ intervals proves the claim.
\end{proof}

\begin{lemma}[Sign changes of $Z$] \label{l.NZ.sign}
There is a constant $C$ such that 
    \[
    \Prob(N_Z(J_n)\ne N^\sharp_Z)\le C \delta^{1/3}\log n.
    \]
\end{lemma}
\begin{proof}
As above, it suffices to show $\Prob(N_Z[s,s+\delta)\ge2)\le C\delta^{4/3}$ for each $s$. Let $z_1<z_2$ be zeros of $Z$ in $[s,s+\delta)$. Rolle's theorem gives $\zeta\in(z_1,z_2)$ with $Z'(\zeta)=0$, so $|Z'(\vartheta)|\le\int_s^{s+\delta}|Z''(t)|dt$ for $\vartheta\in[s,s+\delta]$, and
    \[
    |Z(s+\delta)| = \Bigl|\int_{z_2}^{s+\delta}Z'(t) dt\Bigr| \le\delta\int_s^{s+\delta}|Z''(v)| dv=:R_Z.
    \]
By Cauchy--Schwarz and Lemma \ref{l.EZ}, 
    \[
    \E R_Z^2 \le \delta^3\int_s^{s+\delta} \E[Z''^2(v)]  dv \le (2\lambda+3\lambda^2)\delta^4.
    \]
Since $Z(s+\delta)\sim\mathcal N(0,1)$, for any $R>0$,
    \[
    \Prob(N_Z[s,s+\delta)\ge2)\le R+(2\lambda+3\lambda^2)\delta^4 R^{-2}.
    \]
Choosing $R=\delta^{4/3}$ yields the desired bound.
\end{proof}

\begin{lemma}[Comparison of sign changes] \label{l.sign.fnZ}
There is a constant $C$ such that for every $S\subset\mathbb Z$,
    \[
    |\Prob(N^\sharp_f\in S)-\Prob(N^\sharp_Z\in S)|\le C\bigl(\delta^{1/3}\log n+(\log n)^{3/2}\delta^{-25/6}\kappa_f(J_n)\bigr).
    \]
\end{lemma}
\begin{proof}
Let $X=(f(t_j))_{j=0}^{j_n}$ and $Y=(Z(t_j))_{j=0}^{j_n}$, with covariance matrices $U$ and $V$. Each entry of $U-V$ is bounded by $\kappa_f(J_n)$, so 
    \[
    \|U-V\|_F\le(j_n+1)\kappa_f(J_n).
    \]
Since the claim concerns only the laws of $N^\sharp_f$ and $N^\sharp_Z$, we may realize $X$ and $Y$ on a common probability space as $X=U^{1/2}\mathcal G$ and $Y=V^{1/2}\mathcal G$ with $\mathcal G\sim\mathcal N(0,\Id)$. The Powers--St{\o}rmer inequality \cite{PS70} and $\|A\|_{\mathrm{Tr}}\le\sqrt{\rank A} \|A\|_F$ yield
    \begin{align*}
    \E\|X-Y\|_2^2&=\|U^{1/2}-V^{1/2}\|_F^2 \\
    &\le\|U-V\|_{\mathrm{Tr}} \le(j_n+1)^{1/2}\|U-V\|_F\le(j_n+1)^{3/2}\kappa_f(J_n).
    \end{align*}
If $\sgn X_j\ne\sgn Y_j$, then $|X_j|\le\delta^{4/3}$ or $|X_j-Y_j|\ge\delta^{4/3}$. Since $X_j$ and $Y_j$ are standard Gaussian,
    \[
    \Prob(\exists j:\sgn X_j\ne\sgn Y_j)\le(j_n+1)\delta^{4/3}+\delta^{-8/3} \E\|X-Y\|_2^2.
    \]
On the complementary event, $N^\sharp_f=N^\sharp_Z$. The claim follows from $j_n+1\le3\delta^{-1}\log n$, since $\delta^{-8/3}\delta^{-3/2}=\delta^{-25/6}$.
\end{proof}

\subsection{Concentration theorems}
We combine Corollary \ref{c.ec.N_Z}, the closeness of $\E N_f$ and $\E N_Z$ through $\eta_f$, and the sign-change comparison (Theorem \ref{thm.CI.fn}), and then specialize to $P_n$ and $P_n^*$ (Theorem \ref{thm.CI.core}).

\begin{theorem}[Concentration for $f$]\label{thm.CI.fn}
Let $\eps,c_0>0$, and $I=[1-a_n,1-b_n)\subset[1/2,1)$ with $b_n\ge1/n$ and $|J_n|\ge c_0\log n$. There are $C,c>0$, depending only on $\eps$, $c_0$, and $L$, such that if $\eta_f(J_n)\le\pi\sqrt\lambda \eps/16$, then for every $\delta\in(0,\delta_*]$ and large $n$,
    \[
    \Prob(|N_f(J_n)-\E[N_f(J_n)]| \ge\eps\log n)\le C\bigl(\delta^{1/3}\log n+(\log n)^{3/2}\delta^{-25/6}\kappa_f(J_n)\bigr)+Cn^{-c}.
    \]
\end{theorem}
\begin{proof}
Since $\Var f\equiv1$, the Kac--Rice formula gives 
    \[
    \E N_f(J_n)=\frac1\pi\int_{J_n}\sqrt{\Var f'(t)} dt.
    \]
With $|\sqrt u-\sqrt\lambda|\le|u-\lambda|/\sqrt\lambda$, Lemma \ref{l.EZ}, and $|J_n|\le\log n$,
    \[
    |\E N_f(J_n)-\E N_Z(J_n)|\le\frac{\eta_f(J_n)}{\pi\sqrt\lambda}|J_n|\le\frac\eps{16}\log n.
    \]
Let $S=(\E N_f(J_n)-\eps\log n,\E N_f(J_n)+\eps\log n)$. Then the probability on the left is at most $\Prob(N_f(J_n)\ne N^\sharp_f)+\Prob(N^\sharp_f\notin S)$, and by Lemmas \ref{l.sign.fnZ} and \ref{l.NZ.sign},
    \begin{align*}
    \Prob(N^\sharp_f\notin S) \le \Prob(N_Z(J_n)\notin S) &+ \Prob(N_Z(J_n)\ne N^\sharp_Z)\\
    &+C\bigl(\delta^{1/3}\log n+(\log n)^{3/2}\delta^{-25/6}\kappa_f(J_n)\bigr). 
    \end{align*}
If $N_Z(J_n)\notin S$, then 
    \[
    |N_Z(J_n)-\E N_Z(J_n)|\ge\frac{15}{16}\eps\log n\ge\frac\eps2|J_n|,
    \]
so by Corollary \ref{c.ec.N_Z} (with $\eps/2$) and $|J_n|\ge c_0\log n$, 
    \[
    \Prob(N_Z(J_n)\notin S)\le Cn^{-c}.
    \]
Combining with Lemma \ref{l.Nfn.sign} yields the claim.
\end{proof}

\begin{theorem}[Gaussian core concentration] \label{thm.CI.core}
Let $\eps,c_0>0$, $a_n\le1/2$, $b_n\ge C_{L}\log n/n$ with $\log(a_n/b_n)\ge c_0\log n$, and $I=[1-a_n,1-b_n)$. There are $C,c>0$, depending only on $\eps$, $c_0$, and $L$, such that for large $n$ and $\mathcal I=\pm I$,
    \begin{equation} \label{e.core.a}
    \Prob(|N_{n}(\mathcal I)-\E N_{n}(\mathcal I)|\ge\eps\log n)\le Cn^{-c},
    \end{equation}
and
    \begin{equation}\label{e.core.b}
    \Prob(|N_{n}(\mathcal I^{-1})-\E N_{n}(\mathcal I^{-1})|\ge\eps\log n) \le C\bigl((\log n)^{3/2}(nb_n)^{-1/15}+n^{-c}\bigr).
    \end{equation}
\end{theorem}
\begin{proof}
By the symmetry $\xi_j\mapsto(-1)^j\xi_j$, we may take $\mathcal I=I$, respectively, $I^{-1}$. Then $N_{n}(\mathcal I)=N_{f_n}(J_n)$, respectively, $N_{f_n^*}(J_n)$, almost surely, where $J_n=\tanh^{-1}(I)$. Moreover,
    \[
    |J_n|\ge\frac12\log(a_n/b_n)\ge\frac{c_0}2\log n.
    \]
By Lemma \ref{l.hyp.coupling}, $\kappa_f(J_n)+\eta_f(J_n)$ is bounded by $C/n$ in case \eqref{e.core.a}, and by $C/(nb_n)$ in case \eqref{e.core.b}. In both cases, this tends to $0$ because $nb_n\ge C_{L}\log n$. Hence, $\eta_f(J_n)\le\pi\sqrt\lambda \eps/16$ for large $n$, and Theorem \ref{thm.CI.fn} applies with $c_0/2$ in place of $c_0$.

We take $\delta=n^{-1/5}$ in case \eqref{e.core.a} and $\delta=(nb_n)^{-1/5}$ in case \eqref{e.core.b}. In both cases, $\delta\le\delta_*$ for large $n$ and $\kappa_f(J_n)\le C\delta^5$. Therefore,
    \[
    \delta^{-25/6}\kappa_f(J_n) \ll \delta^{5/6}\le\delta^{1/3},
    \]
and the first bracket in Theorem \ref{thm.CI.fn} is bounded by $C(\log n)^{3/2}\delta^{1/3}$. In case \eqref{e.core.b}, this equals $C(\log n)^{3/2}(nb_n)^{-1/15}$. In case \eqref{e.core.a}, it equals $C(\log n)^{3/2}n^{-1/15}\ll n^{-1/16}$.
\end{proof}

\section{Proof of Theorem \ref{thm.hyperbolic}} \label{s.6}
We decompose $\R$ into $26$ pieces and bound the deviation on each. In the four core pieces, where the mean is of order $\log n$, we use the core estimates of Section \ref{s.5}. In the remaining $22$ pieces, the mean is at most $\frac12\eps'\log n+O(1)$ for $\eps'=\eps/26$, and we use the clustering bounds of Section \ref{s.4}.

Fix $\eps>0$ and let $n$ be large. All constants below depend only on $\eps$ and $L$. For $n$ below a fixed threshold, the claim holds trivially after enlarging $C$. We choose the parameters in this order:
\begin{enumerate}
    \item $C_\eps=\eps'/e^3$;
    \item $C_B\ge\max\{2C_L,C_\eps+1\}$ and $x_0\le x_*$, with $x_*$ from Proposition \ref{p.cluster} (for $\eps'$);
    \item $\beta\in(0,1/4)$ with $\beta\le\beta_{\eps'}$, $\beta\le\eps'/(2e^2)$, and $C_V\beta/\pi\le\eps'/2$.
\end{enumerate}
The following $26$ pieces partition $\R$ up to a null set (zero is placed in $A_0$, the point $1$ in $C_n$, and reciprocal pieces exclude $\pm1$):
    \[
    \pm J,\ J\in\{A_0,A_n,I_n,B_n,F_n,C_n\};\quad \pm J^{-1},\ J\in\{A_0,A_n,I_n^\flat,E_n,B_n,F_n,C_n\}.
    \]
Let $\mathcal Q$ be this set. Almost surely $P_n$ has no zero at $0$ or $\pm1$, so 
    \[
    N_n=\sum_{I\in\mathcal Q}N_n(I) \quad \text{and}\quad  \E N_n=\sum_{I\in\mathcal Q}\E N_n(I).
    \]
If $|N_n-\E N_n|\ge\eps\log n$, then some $I\in\mathcal Q$ has $|N_n(I)-\E N_n(I)|\ge\eps'\log n$. We show that each of these $26$ events has probability at most $Cn^{-c}$.

\textit{Core pieces.} For $\pm I_n$, apply \eqref{e.core.a} with $\eps'$, $c_0=1/2$, and $(a_n,b_n)=(e_n^\beta,1/(ne_n^\beta))$. Here, 
    \[
    b_n\ge C_L\log n/n,\quad  \log(a_n/b_n)=\log n-2\beta\log n/\log\log n\ge\frac12\log n.
    \]
For $\pm(I_n^\flat)^{-1}$, apply \eqref{e.core.b} with $(a_n,b_n)=(e_n^\beta,n^{\beta-1})$, where $\log(a_n/b_n)\ge\frac12\log n$ since $\beta<1/4$, and $(nb_n)^{-1/15}=n^{-\beta/15}$.

\textit{Pieces with small mean.} For $I=\pm A_0^{\pm1}$, $\E N_n(I)\le C$ by Lemma \ref{l.near.0}. For the other pieces, Lemma \ref{l.EN} gives
    \begin{align*}
    \E N_n(I)&\le\frac{C_V}\pi\log(2e_n^{-\beta}),\quad  I\in \{\pm A_n^{\pm1}, \pm B_n^{\pm1}\},\\
    \E N_n(I)&\le\frac{C_V}\pi\log(1+C_B\log n),\quad  I\in\{\pm F_n^{\pm1}\},\\
    \E N_n(I)&\le\frac{C_V}\pi\log(1+C_\eps\log n),\quad  I\in\{\pm C_n^{\pm1}\}.
    \end{align*}
All of these bounds are $o(\log n)$ since $\log(e_n^{-\beta})=\beta\log n/\log\log n$. For $I=\pm E_n^{-1}$,
    \[
    \E N_n(I)\le\frac{C_V}\pi\int_{1-n^{\beta-1}}^{1-1/(ne_n^\beta)}\frac{dx}{1-x+1/n}\le\frac{C_V}\pi(\beta\log n+1)\le\frac{\eps'}2\log n+C .
    \]
In all these cases, $\E N_n(I)<\eps'\log n$ for large $n$, so $|N_n(I)-\E N_n(I)|\ge\eps'\log n$ forces $N_n(I)\ge\eps'\log n$, and we bound this probability:
\begin{itemize}
    \item $\pm A_0^{\pm1}$: Lemma \ref{l.near.0} with $k=\lceil\eps'\log n\rceil$ gives $Cn^{-c\eps'}$.
    \item $\pm A_n^{\pm1}$, $\pm B_n^{\pm1}$: Lemma \ref{l.optimal.An} gives $n^{-\eps'/4}$.
    \item $\pm E_n^{-1}$: Lemma \ref{l.optimal.En} gives $n^{-\eps'}$.
    \item $\pm C_n^{\pm1}$: Lemma \ref{l.near.1} gives $2n^{-2\eps'/3}$.
    \item $\pm F_n^{\pm1}$: Lemma \ref{l.Fn} gives $Cn^{-\eps'/(2K)}$ with $K=O_{\eps,L}(1)$.
\end{itemize}
A union bound over the $26$ pieces completes the proof.


\begin{thebibliography}{99}
\bibitem{ANW25}
    Aguirre, A., Nguyen, H. H. and Wang, J. (2025).
    Concentration of the number of real roots of random polynomials.
    \textit{Electron. J. Probab.} \textbf{30} article no. 129, 1--43. \MR{4947567}
\bibitem{AL21}
    Ancona, M. and Letendre, T. (2021).
    Roots of Kostlan polynomials: moments, strong law of large numbers and central limit theorem.
    \textit{Ann. H. Lebesgue} \textbf{4} 1659--1703. \MR{4353974}
\bibitem{AW09}
    Aza\"{i}s, J.-M. and Wschebor, M. (2009).
    \textit{Level Sets and Extrema of Random Processes and Fields}.
    John Wiley \& Sons, Inc., Hoboken, NJ. \MR{2478201}
\bibitem{BDFZ20}
    Basu, R., Dembo, A., Feldheim, N. and Zeitouni, O. (2020).
    Exponential concentration for zeroes of stationary Gaussian processes.
    \textit{Int. Math. Res. Not. IMRN} \textbf{2020} no. 23, 9769--9796. \MR{4182810}
\bibitem{BD97}
    Bleher, P. and Di, X. (1997).
    Correlations between zeros of a random polynomial.
    \textit{J. Stat. Phys.} \textbf{88} no. 1-2, 269--305. \MR{1468385}
\bibitem{BP32}
    Bloch, A. and P\'{o}lya, G. (1932).
    On the roots of certain algebraic equations.
    \textit{Proc. London Math. Soc. (2)} \textbf{33} no. 2, 102--114. \MR{1576817}
\bibitem{CN25}
    Can, V. H. and Nguyen, O. (2025).
    Concentration inequalities for the number of real zeros of Kac polynomials.
    \textit{Electron. J. Probab.} \textbf{30} Paper No. 71, 23 pp. \MR{4893422}
\bibitem{DM15}
    Dembo, A. and Mukherjee, S. (2015).
    No zero-crossings for random polynomials and the heat equation.
    \textit{Ann. Probab.} \textbf{43} no. 1, 85--118. \MR{3298469}
\bibitem{DPSZ02}
    Dembo, A., Poonen, B., Shao, Q.-M. and Zeitouni, O. (2002).
    Random polynomials having few or no real zeros.
    \textit{J. Amer. Math. Soc.} \textbf{15} no. 4, 857--892. \MR{1915821}
\bibitem{Do21}
    Do, Y. (2021).
    Real roots of random polynomials with coefficients of polynomial growth: a comparison principle and applications.
    \textit{Electron. J. Probab.} \textbf{26} Paper No. 144, 45 pp. \MR{4346676}
\bibitem{Do26}
    Do, Y. (2026).
    A strong law of large numbers for real roots of random polynomials.
    \textit{Ann. Inst. Henri Poincar\'e Probab. Stat.} \textbf{62} no. 3, 2040--2063. \MR{5123060}
\bibitem{DHNV15}
    Do, Y., Nguyen, H. H. and Vu, V. (2015).
    Real roots of random polynomials: expectation and repulsion.
    \textit{Proc. Lond. Math. Soc. (3)} \textbf{111} no. 6, 1231--1260. \MR{3447793}
\bibitem{DN25}
    Do, Y. and Nguyen, N. D. V. (2025).
    Real roots of random polynomials: asymptotics of the variance.
    \textit{Electron. J. Probab.} \textbf{30} article no. 112, 1--37. \MR{4939546}
\bibitem{DNOR26}
    Do, Y., Nguyen, N. D. V. and O'Rourke, S. (2026).
    Real roots of non-centered random polynomials.
    Submitted. Available at \href{https://arxiv.org/abs/2605.26402}{arXiv:2605.26402}.
\bibitem{DONV18}
    Do, Y., Nguyen, O. and Vu, V. (2018).
    Roots of random polynomials with coefficients of polynomial growth.
    \textit{Ann. Probab.} \textbf{46} no. 5, 2407--2494. \MR{3846831}
\bibitem{DV20}
    Do, Y. and Vu, V. (2020).
    Central limit theorems for the real zeros of Weyl polynomials.
    \textit{Amer. J. Math.} \textbf{142} no. 5, 1327--1369. \MR{4150647}
\bibitem{Duren70}
    Duren, P. L. (1970).
    \textit{Theory of $H^p$ Spaces}.
    Academic Press, New York-London.
\bibitem{EMOT53}
    Erd\'elyi, A., Magnus, W., Oberhettinger, F. and Tricomi, F. G. (1953).
    \textit{Higher Transcendental Functions. Vol. 1}.
    McGraw-Hill, New York.
\bibitem{EO56}
    Erd{\H o}s, P. and Offord, A. C. (1956).
    On the number of real roots of a random algebraic equation.
    \textit{Proc. London Math. Soc. (3)} \textbf{6} 139--160. \MR{0073870}
\bibitem{FTZ22}
    FitzGerald, W., Tribe, R. and Zaboronski, O. (2022).
    Asymptotic expansions for a class of Fredholm Pfaffians and interacting particle systems.
    \textit{Ann. Probab.} \textbf{50} no. 6, 2409--2474. \MR{4499280}
\bibitem{GM24}
    Ghosal, P. and Mukherjee, S. (2024).
    Universality of persistence of random polynomials.
    Preprint. Available at \href{https://arxiv.org/abs/2410.20714}{arXiv:2410.20714}.
\bibitem{GR07}
    Gradshteyn, I. S. and Ryzhik, I. M. (2007).
    \textit{Table of Integrals, Series, and Products}, 7th ed.
    Elsevier/Academic Press, Amsterdam. \MR{2360010}
\bibitem{HJ13}
    Horn, R. A. and Johnson, C. R. (2013).
    \textit{Matrix Analysis}, 2nd ed.
    Cambridge Univ. Press, Cambridge.
\bibitem{HKPV09}
    Hough, J. B., Krishnapur, M., Peres, Y. and Vir\'ag, B. (2009).
    \textit{Zeros of Gaussian Analytic Functions and Determinantal Point Processes}.
    University Lecture Series \textbf{51}.
    Amer. Math. Soc., Providence, RI. \MR{2552864}
\bibitem{IM71I}
    Ibragimov, I. A. and Maslova, N. B. (1971).
    The mean number of real zeros of random polynomials. I. Coefficients with zero means.
    \textit{Teor. Verojatnost. i Primenen.} \textbf{16} 229--248. \MR{0286157}.
    English translation: \textit{Theory Probab. Appl.} \textbf{16} no. 2, 228--248.
\bibitem{Jan97}
    Janson, S. (1997).
    \textit{Gaussian Hilbert Spaces}.
    Cambridge Tracts in Mathematics \textbf{129}.
    Cambridge Univ. Press, Cambridge. \url{https://doi.org/10.1017/CBO9780511526169}
\bibitem{Kac43}
    Kac, M. (1943).
    On the average number of real roots of a random algebraic equation.
    \textit{Bull. Amer. Math. Soc.} \textbf{49} 314--320. \MR{0007812}
\bibitem{Kac49}
    Kac, M. (1949).
    On the average number of real roots of a random algebraic equation. II.
    \textit{Proc. London Math. Soc. (2)} \textbf{50} 390--408. \MR{0030713}
\bibitem{KS04}
    Kilbas, A. A. and Saigo, M. (2004).
    A remark on asymptotics of the Gamma function at infinity.
    \textit{RIMS K\^{o}ky\^{u}roku} \textbf{1363} 33--36. \url{http://hdl.handle.net/2433/25303}
\bibitem{Kra99}
    Krattenthaler, C. (1999).
    Advanced determinant calculus.
    \textit{S\'em. Lothar. Combin.} \textbf{42} Art. B42q, 67 pp. \MR{1701596}
\bibitem{LO43}
    Littlewood, J. E. and Offord, A. C. (1943).
    On the number of real roots of a random algebraic equation. III.
    \textit{Rec. Math. [Mat. Sbornik] N.S.} \textbf{12(54)} 277--286. \MR{0009656}
\bibitem{LO45}
    Littlewood, J. E. and Offord, A. C. (1945).
    On the distribution of the zeros and $a$-values of a random integral function. I.
    \textit{J. London Math. Soc.} \textbf{20} 130--136. \MR{0019123}
\bibitem{LO48}
    Littlewood, J. E. and Offord, A. C. (1948).
    On the distribution of zeros and $a$-values of a random integral function. II.
    \textit{Ann. of Math. (2)} \textbf{49} 885--952; errata \textbf{50} (1949) 990--991. \MR{0029981}
\bibitem{M74D}
    Maslova, N. B. (1974).
    The distribution of the number of real roots of random polynomials.
    \textit{Teor. Verojatnost. i Primenen.} \textbf{19} 488--500. \MR{0368136}.
    English translation: \textit{Theory Probab. Appl.} \textbf{19} no. 3, 461--473.
\bibitem{M74V}
    Maslova, N. B. (1974).
    The variance of the number of real roots of random polynomials.
    \textit{Teor. Verojatnost. i Primenen.} \textbf{19} 36--51. \MR{0334327}.
    English translation: \textit{Theory Probab. Appl.} \textbf{19} no. 1, 35--52.
\bibitem{MS13}
    Matsumoto, S. and Shirai, T. (2013).
    Correlation functions for zeros of a Gaussian power series and Pfaffians.
    \textit{Electron. J. Probab.} \textbf{18} no. 49, 1--18. \MR{3048121}
\bibitem{NS12}
    Nazarov, F. and Sodin, M. (2012).
    Correlation functions for random complex zeroes: strong clustering and local universality.
    \textit{Comm. Math. Phys.} \textbf{310} no. 1, 75--98. \MR{2885614}
\bibitem{HN23}
    Nguyen, H. H. (2023).
    Concentration of the number of intersections of random eigenfunctions on flat tori.
    \textit{Proc. Amer. Math. Soc.} \textbf{151} 3127--3143. \MR{4579384}
\bibitem{NNV16}
    Nguyen, H. H., Nguyen, O. and Vu, V. (2016).
    On the number of real roots of random polynomials.
    \textit{Commun. Contemp. Math.} \textbf{18} no. 4, 1550052, 17 pp. \MR{3493213}
\bibitem{NZ24}
    Nguyen, H. H. and Zeitouni, O. (2024).
    Exponential concentration for the number of roots of random trigonometric polynomials.
    \textit{Ann. Inst. Henri Poincar\'e Probab. Stat.} \textbf{60} no. 2, 1077--1089. \MR{4757518}
\bibitem{N26}
    Nguyen, N. D. V. (2026).
    Logarithmic variance of the number of real zeros of generalized Kac polynomials.
    Preprint. Available at \href{https://arxiv.org/abs/2611.39912}{arXiv:2611.39912}.
\bibitem{NV21}
    Nguyen, O. and Vu, V. (2021).
    Random polynomials: central limit theorems for the real roots.
    \textit{Duke Math. J.} \textbf{170} no. 17, 3745--3813. \MR{4340724}
\bibitem{NV22}
    Nguyen, O. and Vu, V. (2022).
    Roots of random functions: a framework for local universality.
    \textit{Amer. J. Math.} \textbf{144} 1--74. \MR{4367414}
\bibitem{PS18}
    Poplavskyi, M. and Schehr, G. (2018).
    Exact persistence exponent for the $2D$-diffusion equation and related Kac polynomials.
    \textit{Phys. Rev. Lett.} \textbf{121} 150601. \url{https://doi.org/10.1103/PhysRevLett.121.150601}
\bibitem{PS70}
    Powers, R. T. and St{\o}rmer, E. (1970).
    Free states of the canonical anticommutation relations.
    \textit{Comm. Math. Phys.} \textbf{16} 1--33.
\bibitem{Rud87}
    Rudin, W. (1987).
    \textit{Real and Complex Analysis}, 3rd ed.
    McGraw-Hill Book Co., New York.
\bibitem{SM07}
    Schehr, G. and Majumdar, S. N. (2007).
    Statistics of the number of zero crossings: from random polynomials to the diffusion equation.
    \textit{Phys. Rev. Lett.} \textbf{99} 060603. \url{https://doi.org/10.1103/PhysRevLett.99.060603}
\bibitem{SM08}
    Schehr, G. and Majumdar, S. N. (2008).
    Real roots of random polynomials and zero crossing properties of diffusion equation.
    \textit{J. Stat. Phys.} \textbf{132} no. 2, 235--273. \MR{2415102}
\bibitem{SS03}
    Stein, E. M. and Shakarchi, R. (2003).
    \textit{Complex Analysis}.
    Princeton Lectures in Analysis \textbf{2}.
    Princeton Univ. Press, Princeton, NJ. \MR{1976398}
\bibitem{St69}
    Stevens, D. C. (1969).
    The average number of real zeros of a random polynomial.
    \textit{Comm. Pure Appl. Math.} \textbf{22} 457--477. \MR{0251003}
\bibitem{TV15}
    Tao, T. and Vu, V. (2015).
    Local universality of zeroes of random polynomials.
    \textit{Int. Math. Res. Not. IMRN} \textbf{2015} no. 13, 5053--5139. \MR{3439098}
\end{thebibliography}
\end{document}